\documentclass[12pt]{amsart}

\usepackage{amsmath,amssymb,amsthm,mathtools}
\usepackage{enumitem}
\usepackage{mathrsfs}
\usepackage{booktabs}
\usepackage{xcolor}
\usepackage{aliascnt}
\definecolor{refblue}{RGB}{0,27,126}
\definecolor{citegreen}{RGB}{0,126,68}
\usepackage[
  colorlinks=true,
  linkcolor=refblue,
  citecolor=citegreen,
  urlcolor=purple,
  filecolor=purple]{hyperref}
\hypersetup{pdftitle={Proof of the Generalized Payne--P\'olya--Weinberger Conjecture},pdfauthor={Daguang Chen, Chengxi Yang}}
\usepackage[nameinlink,capitalize,noabbrev]{cleveref}
\usepackage{microtype}
\usepackage{needspace}
\usepackage[a4paper, left=2.7cm, right=2.7cm, top=2.5cm, bottom=2.5cm]{geometry}

\DeclareTextSymbolDefault{\textsection}{OMS}
\AtBeginDocument{{\fontsize{7}{8}\selectfont}}

\numberwithin{equation}{section}

\newtheorem{theorem}{Theorem}[section]

\newaliascnt{proposition}{theorem}
\newtheorem{proposition}[proposition]{Proposition}
\aliascntresetthe{proposition}

\newaliascnt{lemma}{theorem}
\newtheorem{lemma}[lemma]{Lemma}
\aliascntresetthe{lemma}

\newaliascnt{corollary}{theorem}
\newtheorem{corollary}[corollary]{Corollary}
\aliascntresetthe{corollary}

\theoremstyle{definition}
\newaliascnt{definition}{theorem}

\aliascntresetthe{definition}

\newaliascnt{remark}{theorem}
\newtheorem{remark}[remark]{Remark}
\aliascntresetthe{remark}

\crefname{theorem}{Theorem}{theorems}
\Crefname{theorem}{Theorem}{Theorems}
\crefname{proposition}{Proposition}{propositions}
\Crefname{proposition}{Proposition}{Propositions}
\crefname{lemma}{Lemma}{lemmas}
\Crefname{lemma}{Lemma}{Lemmas}
\crefname{corollary}{Corollary}{corollaries}
\Crefname{corollary}{Corollary}{Corollaries}
\crefname{definition}{Definition}{definitions}
\Crefname{definition}{Definition}{Definitions}
\crefname{remark}{Remark}{remarks}
\Crefname{remark}{Remark}{Remarks}

\newcommand{\R}{\mathbb R}
\newcommand{\B}{\mathbb B}
\newcommand{\dd}{\,d}
\newcommand{\eps}{\varepsilon}
\newcommand{\tr}{\operatorname{tr}}
\newcommand{\Span}{\operatorname{span}}
\newcommand{\Id}{\mathrm I}
\newcommand{\E}{\mathcal E}
\newcommand{\C}{\mathbb C}
\newcommand{\D}{\mathbb D}
\newcommand{\J}{\mathcal J}
\newcommand{\Div}{\operatorname{div}}
\newcommand{\capH}{\operatorname{Cap}_{H^1}}

\newcommand{\jz}{j_{0,1}}
\newcommand{\jo}{j_{1,1}}
\newcommand{\jzd}{j_{0,1}^2}
\newcommand{\jod}{j_{1,1}^2}
\newcommand{\jdiff}{(j_{1,1}^2-j_{0,1}^2)}
\newcommand{\jratio}{\frac{j_{1,1}^2}{j_{0,1}^2}}
\newcommand{\qmax}{\frac{K_2}{1+K_2}}
\newcommand{\jration}{\frac{j_{n/2,1}^2}{j_{n/2-1,1}^2}}

\title[The Generalized Payne--P\'olya--Weinberger Conjecture]
{Proof of the Generalized Payne--P\'olya--Weinberger Conjecture}

\author{Daguang Chen}
\email{dgchen@tsinghua.edu.cn}
\author{Chengxi Yang}
\email{ycx24@mails.tsinghua.edu.cn}
\address{Department of Mathematical Sciences, Tsinghua University, Beijing 100084, P. R. China.}

\thanks{The authors were supported by NSFC grant No. 11831005 and NSFC-FWO W2521103.}
\date{}

\begin{document}

\begin{abstract}
    Let $\Omega\subset\R^n$, $n\geq2$, be a bounded connected open set, and let $\lambda_k(\Omega)$ denote the $k^{\mathrm{th}}$ Dirichlet eigenvalue of $-\Delta$ on $\Omega$, counted with multiplicity. We give an affirmative answer to the generalized Payne--P\'olya--Weinberger conjecture \cite{PaynePolyaWeinberger1956,Ashbaugh1999,Hen06} by establishing
    \begin{equation*}
        \frac{\lambda_2(\Omega)+\cdots+\lambda_{n+1}(\Omega)}{\lambda_1(\Omega)}
        \leq n\,\frac{j_{n/2,1}^2}{j_{n/2-1,1}^2},
    \end{equation*}
    where $j_{\nu,1}$ denotes the first positive zero of the Bessel function $J_\nu$ of the first kind of order $\nu$. Equality holds if and only if $\Omega$ agrees with a ball up to a set of zero Sobolev $H^1$-capacity. In particular, for $n=2$ we establish
    \begin{equation*}
        \frac{\lambda_2(\Omega)+\lambda_3(\Omega)}{\lambda_1(\Omega)}
        \leq2\,\frac{j_{1,1}^2}{j_{0,1}^2},
    \end{equation*}
    resolving the original conjecture of Payne, P\'olya, and Weinberger \cite{PaynePolyaWeinberger1956} for a plane membrane.
\end{abstract}

\maketitle
\enlargethispage{2pt}

\section{Introduction}\label{sec:introduction}
Let $\Omega\subset\R^n$, $n\geq2$, be a bounded connected open set, and consider the Dirichlet eigenvalue problem
\begin{equation}\label{eq:dirichlet}
    \begin{cases}
        -\Delta u=\lambda(\Omega)u,&\text{in }\Omega,\\
        u=0,&\text{on }\partial\Omega,
    \end{cases}
\end{equation}
where $u\not\equiv0$ and the boundary condition is understood in the weak sense $u\in H^1_0(\Omega)$. The eigenvalues of \eqref{eq:dirichlet}, listed in nondecreasing order and counted with multiplicity, form an unbounded sequence
\begin{equation*}
    0<\lambda_1(\Omega)<\lambda_2(\Omega)\leq\lambda_3(\Omega)\leq\cdots\to+\infty.
\end{equation*}

Let $\B^n:=\bigl\{x\in\R^n:|x|<1\bigr\}$ denote the open unit ball in $\R^n$, and write $\D=\B^2$ for the unit disk. By separation of variables in spherical coordinates and the interlacing of Bessel zeros \cite[\S10.21]{DLMF}, the first $n+1$ Dirichlet eigenvalues of $-\Delta$ on $\B^n$ are
\begin{equation*}
    \lambda_1(\B^n)=j_{n/2-1,1}^2,
    \qquad
    \lambda_2(\B^n)=\cdots=\lambda_{n+1}(\B^n)=j_{n/2,1}^2,
\end{equation*}
where $j_{\nu,k}$ denotes the $k^{\mathrm{th}}$ positive zero of the Bessel function $J_\nu$ of the first kind of order $\nu$.

In two foundational papers \cite{PaynePolyaWeinberger1955,PaynePolyaWeinberger1956}, Payne, P\'olya, and Weinberger (PPW) initiated the study of universal inequalities for ratios of low Dirichlet eigenvalues of a planar membrane, proving that for any bounded domain $\Omega\subset\R^2$,
\begin{equation}\label{eq:original}
    \frac{\lambda_2(\Omega)}{\lambda_1(\Omega)}\leq3
    \qquad\text{and}\qquad
    \frac{\lambda_2(\Omega)+\lambda_3(\Omega)}{\lambda_1(\Omega)}\leq6.
\end{equation}
They further conjectured \cite{PaynePolyaWeinberger1956} that both ratios attain their maxima on the disk $\D$:
\begin{equation}\label{eq:ppw-ratio-conj}
    \frac{\lambda_2(\Omega)}{\lambda_1(\Omega)}
    \leq\frac{\lambda_2(\D)}{\lambda_1(\D)}
\end{equation}
and
\begin{equation}\label{eq:ppw-sum-conj}
    \frac{\lambda_2(\Omega)+\lambda_3(\Omega)}{\lambda_1(\Omega)}
    \leq\frac{\lambda_2(\D)+\lambda_3(\D)}{\lambda_1(\D)}.
\end{equation}
Throughout this paper, we refer to \eqref{eq:ppw-ratio-conj} as the \emph{Payne--P\'olya--Weinberger conjecture} and to \eqref{eq:ppw-sum-conj} as the \emph{generalized Payne--P\'olya--Weinberger conjecture}.

In support of \eqref{eq:ppw-sum-conj}, Payne, P\'olya, and Weinberger \cite[\S16(a)--(c)]{PaynePolyaWeinberger1956} tested circular sectors, rectangles, and three particular triangles, and observed that the first variation of $\lambda_2(\Omega)+\lambda_3(\Omega)$ at the disk is proportional to that of $\lambda_1(\Omega)$. They also noted that Szeg\H{o} had verified the consistency of the conjecture with his calculations for nearly circular membranes \cite{Szego1954}.

The ratio conjecture \eqref{eq:ppw-ratio-conj} attracted sustained attention over the following decades. In the plane, Brands \cite{Brands1964} lowered the upper bound $3$ to $\bigl(5+\sqrt{33}\bigr)/4<2.687$, and de~Vries \cite{Vr67} reduced it further to $2.658$. In 1969, Thompson \cite{Thompson1969} conjectured that the ball maximizes $\lambda_2(\Omega)/\lambda_1(\Omega)$ in every dimension, and in 1983 Chiti \cite{Ch83} applied spherical rearrangement to sharpen the planar bound to approximately $2.586$. Ashbaugh and Benguria announced their result in 1991 \cite{AshbaughBenguria1991} and in 1992 published two proofs \cite{AshbaughBenguria1992,AshbaughBenguria1992Second} of the Payne--P\'olya--Weinberger conjecture in every dimension $n\geq2$:
\begin{equation}\label{eq:ratio}
    \frac{\lambda_2(\Omega)}{\lambda_1(\Omega)}
    \leq\frac{\lambda_2(\B^n)}{\lambda_1(\B^n)}
    =\frac{j_{n/2,1}^2}{j_{n/2-1,1}^2},
\end{equation}
with equality if and only if $\Omega$ agrees with a ball up to a set of zero Sobolev $H^1$-capacity. The equality statement in this form also follows from \cref{thm:main}, since $n\lambda_2(\Omega)\leq\sum_{i=2}^{n+1}\lambda_i(\Omega)$. For accounts of the ratio inequality, see Henrot \cite[\S6.2.1 and Remark~6.2.5]{Hen06}, Kesavan \cite[\S\S4.3--4.4]{Kesavan}, and Levitin, Mangoubi, and Polterovich \cite[\S5.4]{LevitinMangoubiPolterovich2023}. The sharp bound \eqref{eq:ratio} is commonly referred to as the $n$-dimensional Payne--P\'olya--Weinberger conjecture.

For a prescribed first Dirichlet eigenvalue, Ashbaugh and Benguria \cite{AB01} showed that a geodesic ball maximizes the second Dirichlet eigenvalue among domains contained in a hemisphere of $\mathbb S^n$. Benguria and Linde \cite{BL07} proved the corresponding result in hyperbolic space $\mathbb H^n$.

In the plane, the sum conjecture \eqref{eq:ppw-sum-conj} asks whether any excess of $\lambda_3(\Omega)/\lambda_1(\Omega)$ over its disk value is always offset by the corresponding deficit in $\lambda_2(\Omega)/\lambda_1(\Omega)$. Since $\lambda_2(\B^n)$ has multiplicity $n$, the natural higher-dimensional analogue asks whether $\lambda_2(\Omega)$ in \eqref{eq:ratio} may be replaced by the arithmetic mean of $\lambda_2(\Omega),\ldots,\lambda_{n+1}(\Omega)$. In 1993, Ashbaugh and Benguria \cite[p.~1647]{AshbaughBenguria1993} recorded this conjectured sharp bound for the sum, and following their subsequent investigations \cite{AB94c,AshbaughBenguria1994,AshbaughBenguria1996}, Ashbaugh \cite[Problem~1, p.~14, (5)]{Ashbaugh1999} formulated the generalized Payne--P\'olya--Weinberger conjecture in arbitrary dimension $n\geq2$:
\begin{equation}\label{eq:ppwA-sum-conj}
    \frac{\lambda_2(\Omega)+\cdots+\lambda_{n+1}(\Omega)}{\lambda_1(\Omega)}
    \leq\frac{\lambda_2(\B^n)+\cdots+\lambda_{n+1}(\B^n)}{\lambda_1(\B^n)}
    =n\,\frac{j_{n/2,1}^2}{j_{n/2-1,1}^2}.
\end{equation}

The conjecture \eqref{eq:ppwA-sum-conj} has since appeared prominently among the central open problems in spectral geometry. In 2006, Henrot \cite[\S6.2.3, p.~92]{Hen06} listed \eqref{eq:ppw-sum-conj} and \eqref{eq:ppwA-sum-conj} as Open Problem~13 in his monograph, while Kesavan \cite[\S4.7, p.~123]{Kesavan} highlighted the sum conjecture as one of the two PPW conjectures still unresolved. In 2007, Ashbaugh and Benguria \cite[\S15, (15.1)--(15.2)]{AshbaughBenguria2007} placed it first among what they regarded as ``the most significant outstanding problems concerning eigenvalue ratios,'' and Ashbaugh \cite[p.~401, Problem~(3)]{OW09} posed it again at Oberwolfach in 2009.

Our main theorem resolves the generalized Payne--P\'olya--Weinberger conjecture in every dimension $n\geq2$.

\begin{theorem}\label{thm:main}\label{thm:plane}
    Let $n\geq2$ and let $\Omega\subset\R^n$ be a bounded connected open set. Then
    \begin{equation}\label{eq:main}
        \frac{\lambda_2(\Omega)+\cdots+\lambda_{n+1}(\Omega)}{\lambda_1(\Omega)}
        \leq n\,\frac{j_{n/2,1}^2}{j_{n/2-1,1}^2}.
    \end{equation}
    In particular, for $n=2$,
    \begin{equation}\label{eq:plane}
        \frac{\lambda_2(\Omega)+\lambda_3(\Omega)}{\lambda_1(\Omega)}
        \leq2\,\frac{j_{1,1}^2}{j_{0,1}^2}.
    \end{equation}
    In every case, equality holds if and only if there exists an open ball $B\subset\R^n$ such that $\capH(\Omega\mathbin{\triangle}B)=0$.
\end{theorem}

Here $\Omega\mathbin{\triangle}B=(\Omega\setminus B)\cup(B\setminus\Omega)$ denotes the symmetric difference, and the Sobolev $H^1$-capacity of a subset $E\subset\R^n$ is defined by
\begin{equation}\label{eq:intro-capacity}
    \capH(E)=\inf\left\{\|v\|_{H^1(\R^n)}^2\;\middle|\;v\in H^1(\R^n),\ v\geq1\ \text{a.e.\ in some open }U\supset E\right\},
\end{equation}
where $\|v\|_{H^1(\R^n)}^2:=\int_{\R^n}\bigl(|\nabla v|^2+v^2\bigr)\dd x$. Whenever $\capH(\Omega\mathbin{\triangle}B)=0$, the spaces $H^1_0(\Omega)$ and $H^1_0(B)$ coincide as closed subspaces of $H^1(\R^n)$ after extension by zero, as we verify in \Cref{subsec:variational}. In particular, because a single point has zero $H^1$-capacity for $n\geq2$, puncturing a ball leaves its Dirichlet spectrum unchanged; among Lipschitz domains, equality holds exclusively for balls.

\begin{remark}
    After we submitted the second version of this paper to arXiv, Huang, Song, Zhou, and Zou \cite[Theorem~1.1(i) and Appendix~B]{HSZZsum} posted a preprint on arXiv in which they claim an independent proof of \eqref{eq:main} for all $n\geq2$. Their argument uses a computer-assisted sign estimate on the unit ball.
\end{remark}

\begin{remark}
    Mao, Sun, and Zeng \cite[Assumption~7.5 and Theorem~7.6]{Weight} proved \eqref{eq:main} for bounded Lipschitz domains assuming that the Rayleigh quotients of their $n$ orthonormal trial functions sum to at most $n\lambda_2(\Omega^*)$, where $\Omega^*$ is a ball of volume $|\Omega|$.
\end{remark}

\subsection{Earlier bounds for the generalized Payne--P\'olya--Weinberger conjecture}\label{subsec:history}
To prove the second inequality in \eqref{eq:original}, Payne, P\'olya, and Weinberger \cite[\S13]{PaynePolyaWeinberger1956} chose the origin and coordinate axes so that $u_1$, $x_1 u_1$, and $x_2 u_1$ are mutually orthogonal in $L^2(\Omega)$, where $u_1$ is a first Dirichlet eigenfunction, and applied the Rayleigh--Ritz principle to their linear span. In 1964, Brands \cite{Brands1964} sharpened their estimate to
\begin{equation*}
    \frac{\lambda_2(\Omega)+\lambda_3(\Omega)}{\lambda_1(\Omega)}\leq5+\frac{\lambda_1(\Omega)}{\lambda_2(\Omega)}.
\end{equation*}
Combining this with the inequality $\lambda_3(\Omega)\leq\lambda_1(\Omega)+2\lambda_2(\Omega)$ of Payne, P\'olya, and Weinberger \cite[p.~289, $(4')$]{PaynePolyaWeinberger1956}, he deduced
\begin{equation*}
    \frac{\lambda_2(\Omega)+\lambda_3(\Omega)}{\lambda_1(\Omega)}
    \leq\min\left\{1+3\frac{\lambda_2(\Omega)}{\lambda_1(\Omega)},\,5+\frac{\lambda_1(\Omega)}{\lambda_2(\Omega)}\right\}
    \leq3+\sqrt{7}.
\end{equation*}

In 1969, Thompson \cite{Thompson1969} extended the first inequality in \eqref{eq:original} to $\R^n$. The PPW argument also extends to the sum \cite[(3.41)]{AshbaughSurvey1999}, giving the two bounds
\begin{equation*}
    \frac{\lambda_2(\Omega)}{\lambda_1(\Omega)}\leq1+\frac{4}{n}
    \qquad\text{and}\qquad
    \frac{\lambda_2(\Omega)+\cdots+\lambda_{n+1}(\Omega)}{\lambda_1(\Omega)}\leq n+4.
\end{equation*}
In 1980, Hile and Protter \cite[p.~531, (3.4)]{HileProtter1980} strengthened the planar bound on $\lambda_3(\Omega)$ used by Brands to
\begin{equation*}
    \lambda_3(\Omega)\leq\lambda_1(\Omega)+\lambda_2(\Omega)+\sqrt{\lambda_1(\Omega)^2-\lambda_1(\Omega)\lambda_2(\Omega)+\lambda_2(\Omega)^2},
\end{equation*}
which together with Brands's inequality yields $\left(\lambda_2(\Omega)+\lambda_3(\Omega)\right)/\lambda_1(\Omega)<5.622$.

The sharp ratio inequality \eqref{eq:ratio} immediately implies \eqref{eq:main} whenever $\lambda_2(\Omega)=\cdots=\lambda_{n+1}(\Omega)$. In 1993, Ashbaugh and Benguria \cite[Theorem~3.5]{AshbaughBenguria1993} established \eqref{eq:main} for domains invariant under rotations through $\pi/2$ in every coordinate plane, and for general domains in $\R^n$ extended Brands's estimate to
\begin{equation*}
    \frac{\lambda_2(\Omega)+\cdots+\lambda_{n+1}(\Omega)}{\lambda_1(\Omega)}\leq n+3+\frac{\lambda_1(\Omega)}{\lambda_2(\Omega)},
\end{equation*}
a refinement that, as Ashbaugh \cite[(3.43)]{AshbaughSurvey1999} noted, was already known to Hile and Protter. In 1994 and 1996, Ashbaugh and Benguria \cite{AshbaughBenguria1994,AshbaughBenguria1996} obtained further improvements in the plane by analyzing the joint range of $\bigl(\lambda_2(\Omega)/\lambda_1(\Omega),\lambda_3(\Omega)/\lambda_1(\Omega)\bigr)$.

\vspace{0.2cm}
In \Cref{tab:history}, the superscripts $+$ and $-$ indicate values slightly above and below the displayed decimals, respectively. The Hile--Protter and Yang bounds in the table follow by combining their respective estimates for $\lambda_3(\Omega)$ with Brands's inequality.
\begin{table}[htbp]
    \centering
    \caption{Successive universal upper bounds for $\left(\lambda_2(\Omega)+\lambda_3(\Omega)\right)/\lambda_1(\Omega)$ on bounded planar domains (the sharp disk value is $2j_{1,1}^2/j_{0,1}^2\approx5.0775$).}\label{tab:history}
    \renewcommand{\arraystretch}{1.2}
    \setlength{\tabcolsep}{10pt}
    \begin{tabular}{@{}clc@{}}
        \toprule
        Year & Reference & Upper bound \\
        \midrule
        1956 & Payne, P\'olya, and Weinberger \cite{PaynePolyaWeinberger1956} & $6$ \\
        1964 & Brands \cite{Brands1964} & $3+\sqrt{7}\approx5.646^{-}$ \\
        1980 & Hile and Protter \cite{HileProtter1980} & $5.622^{-}$ \\
        1980 & Marcellini \cite{Marcellini1980} & $\bigl(15+\sqrt{345}\bigr)/6\approx5.5957^{-}$ \\
        1991 & H.~C.~Yang \cite{Yang1991} & $5.5907^{+}$ \\
        1994 & Ashbaugh and Benguria \cite{AshbaughBenguria1994} & $5.5248^{+}$ \\
        1996 & Ashbaugh and Benguria \cite{AshbaughBenguria1996} & $5.50661^{-}$ \\
        \bottomrule
    \end{tabular}
\end{table}

In 2011, the first author and Zheng \cite[Theorem~2.1, Corollaries~2.2--2.3, and (1.10) on p.~1578]{ChenZheng2011} further refined Brands's inequality and reported the following bound for bounded planar domains:
\begin{equation}\label{eq:chen-zheng}
    \frac{\lambda_2(\Omega)+\lambda_3(\Omega)}{\lambda_1(\Omega)}\leq5.3507^{-}.
\end{equation}
The bound \eqref{eq:chen-zheng} improved upon Ashbaugh and Benguria's $5.50661^{-}$ and, to our knowledge, was the smallest universal upper bound reported in the refereed literature prior to the present work.

\subsection{The Ashbaugh--Benguria inequality for reciprocal gaps and its extensions}\label{subsec:reciprocal}
In 1993, Ashbaugh and Benguria \cite{AB93Neumann,AshbaughBenguria1993} asked whether, among bounded domains in $\R^n$, the ball minimizes the sum of the reciprocals of the first $n$ normalized gaps above $\lambda_1(\Omega)$. More precisely, they conjectured the sharp inequality
\begin{equation}\label{eq:reciprocal}
    \sum_{i=1}^n\frac{\lambda_1(\Omega)}{\lambda_{i+1}(\Omega)-\lambda_1(\Omega)}
    \geq\frac{n j_{n/2-1,1}^2}{j_{n/2,1}^2-j_{n/2-1,1}^2}.
\end{equation}
Using a rearrangement argument due to Chiti \cite{Chiti1981,Ch83}, Ashbaugh and Benguria \cite{AshbaughBenguria1993} proved that
\begin{equation*}
    \sum_{i=1}^n\frac{\lambda_1(\Omega)}{\lambda_{i+1}(\Omega)-\lambda_1(\Omega)}
    \geq\frac{2j_{n/2-1,1}^2+n(n-4)}6.
\end{equation*}
The relative error of this bound is $O(1/n)$ as $n\to+\infty$. For a related minimization problem, see Henrot \cite[\S6.2.3, p.~92, Open Problem~15]{Hen06}.

In 2021, Wang and Xia \cite[Theorem~1.1]{WangXia2021} established the sharp lower bound for the sum of the reciprocals of the first $n-1$ normalized gaps on smooth bounded domains in $\R^n$. In 2026, Li, Tang, and Zhang \cite[Theorem~1.2]{LiTangZhang2026} established the Ashbaugh--Benguria inequality \eqref{eq:reciprocal} for arbitrary bounded domains and discussed the equality case. With the capacity defined in \eqref{eq:intro-capacity}, the equality characterization also follows from \cref{cor:reciprocal} below.

In 1999, Ashbaugh \cite[Problem~6, p.~17, (17)--(18)]{Ashbaugh1999} observed that the generalized Payne--P\'olya--Weinberger conjecture \eqref{eq:main} is stronger than \eqref{eq:reciprocal}. In turn, \eqref{eq:reciprocal} implies the sharp ratio bound \eqref{eq:ratio}. See also Li, Tang, and Zhang \cite[\S1.3]{LiTangZhang2026} and the discussion following (1.10) in Song and Zhang \cite{SongZhang2026}.

For $\Omega$ as in \cref{thm:main}, put
\begin{equation*}
    K_n=\frac{\lambda_2(\B^n)}{\lambda_1(\B^n)}=\frac{j_{n/2,1}^2}{j_{n/2-1,1}^2}.
\end{equation*}
These implications follow by comparing the minimum, the harmonic mean, and the arithmetic mean of the normalized gaps,
\begin{equation*}
    \frac{\lambda_2(\Omega)-\lambda_1(\Omega)}{\lambda_1(\Omega)}
    \leq\left(\frac1n\sum_{i=1}^n\frac{\lambda_1(\Omega)}{\lambda_{i+1}(\Omega)-\lambda_1(\Omega)}\right)^{-1}
    \leq\frac1n\sum_{i=1}^n\frac{\lambda_{i+1}(\Omega)-\lambda_1(\Omega)}{\lambda_1(\Omega)}
    \leq K_n-1,
\end{equation*}
where the last inequality is precisely \eqref{eq:main}. In fact, \cref{thm:main} gives sharp bounds for every partial sum and yields the following refinement of \eqref{eq:reciprocal} with an explicit remainder term.

\begin{corollary}\label{cor:reciprocal}
    For every $1\leq k\leq n$, we have
    \begin{equation}\label{eq:partial-sums}
        \sum_{i=1}^k\lambda_{i+1}(\Omega)\leq k K_n\lambda_1(\Omega)
    \end{equation}
    and
    \begin{equation*}
        \sum_{i=1}^k\frac{\lambda_1(\Omega)}{\lambda_{i+1}(\Omega)-\lambda_1(\Omega)}
        \geq\frac{k}{K_n-1}+\frac1{(K_n-1)^2}
        \sum_{i=1}^k\frac{(\lambda_{i+1}(\Omega)-K_n\lambda_1(\Omega))^2}{\lambda_1(\Omega)(\lambda_{i+1}(\Omega)-\lambda_1(\Omega))}.
    \end{equation*}
    In particular, \eqref{eq:reciprocal} holds. Equality in any of these inequalities occurs if and only if $\Omega$ agrees with a ball up to a set of zero $H^1$-capacity. Among Lipschitz domains with prescribed first eigenvalue, the ball is, up to translation, the unique maximizer of the partial sum of eigenvalues and the unique minimizer of the corresponding sum of reciprocal gaps.
\end{corollary}

\begin{proof}
    By the ordering of the eigenvalues and \cref{thm:main},
    \begin{equation*}
        \frac1k\sum_{i=1}^k\lambda_{i+1}(\Omega)
        \leq\frac1n\sum_{i=1}^n\lambda_{i+1}(\Omega)\leq K_n\lambda_1(\Omega).
    \end{equation*}
    This proves \eqref{eq:partial-sums}. Summing the identity
    \begin{equation*}
        \begin{aligned}
            \frac{\lambda_1(\Omega)}{\lambda_{i+1}(\Omega)-\lambda_1(\Omega)}
            =\frac1{K_n-1}+\frac{K_n\lambda_1(\Omega)-\lambda_{i+1}(\Omega)}{(K_n-1)^2\lambda_1(\Omega)}+\frac{\bigl(\lambda_{i+1}(\Omega)-K_n\lambda_1(\Omega)\bigr)^2}
            {(K_n-1)^2\lambda_1(\Omega)\bigl(\lambda_{i+1}(\Omega)-\lambda_1(\Omega)\bigr)}
        \end{aligned}
    \end{equation*}
    over $1\leq i\leq k$ gives the desired inequality, since the sum of the middle terms is nonnegative. Taking $k=n$ and dropping the remainder gives \eqref{eq:reciprocal}.

    Equality in either estimate, or in \eqref{eq:reciprocal} when $k=n$, forces the sum of the middle terms to vanish, so both averages above equal $K_n\lambda_1(\Omega)$. Hence equality holds in \cref{thm:main}. Conversely, if $\Omega$ agrees with a ball up to a set of zero $H^1$-capacity, then $\lambda_2(\Omega)=\cdots=\lambda_{n+1}(\Omega)=K_n\lambda_1(\Omega)$, and equality holds throughout.

    Suppose now that $\Omega$ is Lipschitz and that $\capH(\Omega\mathbin{\triangle}B)=0$ for some ball $B$. Since $|\Omega\mathbin{\triangle}B|=0$ and $\Omega$ is open, we have $\Omega\subset B$. If $B\setminus\Omega$ were nonempty, the exterior cone condition at the boundary points of $\Omega$ would imply that $|B\setminus\Omega|>0$, a contradiction. Thus $\Omega=B$. Prescribing $\lambda_1(\Omega)$ determines the radius of $B$, which proves the uniqueness up to translation.
\end{proof}

More generally, Jensen's inequality applied to the first $k$ normalized gaps gives the following result.
\begin{corollary}\label{cor:concave}
    Let $f\colon(0,+\infty)\to\R$ be increasing and concave. For every $1\leq k\leq n$,
    \begin{equation*}
        \frac1k\sum_{i=1}^k f\left(\frac{\lambda_{i+1}(\Omega)-\lambda_1(\Omega)}{\lambda_1(\Omega)}\right)\leq f(K_n-1).
    \end{equation*}
    If $f$ is strictly increasing, equality holds if and only if $\Omega$ agrees with a ball up to a set of zero $H^1$-capacity.
\end{corollary}

\begin{proof}
    By Jensen's inequality, the monotonicity of $f$ and \eqref{eq:partial-sums},
    \begin{equation*}
        \frac1k\sum_{i=1}^k f\left(\frac{\lambda_{i+1}(\Omega)-\lambda_1(\Omega)}{\lambda_1(\Omega)}\right)
        \leq f\left(\frac1{k\lambda_1(\Omega)}\sum_{i=1}^k\lambda_{i+1}(\Omega)-1\right)
        \leq f(K_n-1).
    \end{equation*}
    If $f$ is strictly increasing, equality implies equality in \eqref{eq:partial-sums}. The converse follows from the spectrum of the ball.
\end{proof}

Taking $f(t)=\log(a+t)$ and $f(t)=-(a+t)^{-p}$, respectively, gives, for $a\geq0$ and $p>0$,
\begin{equation*}
    \begin{aligned}
        \prod_{i=1}^k\left(a+\frac{\lambda_{i+1}(\Omega)-\lambda_1(\Omega)}{\lambda_1(\Omega)}\right)&\leq(a+K_n-1)^k,\\
        \sum_{i=1}^k\left(a+\frac{\lambda_{i+1}(\Omega)-\lambda_1(\Omega)}{\lambda_1(\Omega)}\right)^{-p}&\geq\frac{k}{(a+K_n-1)^p}.
    \end{aligned}
\end{equation*}
The choices $a=0$ and $a=1$ give sharp inequalities for the gaps and the eigenvalues, respectively. Taking $f(t)=-e^{-st}$ gives
\begin{equation*}
    \sum_{i=1}^k e^{-s\lambda_{i+1}(\Omega)/\lambda_1(\Omega)}\geq k e^{-sK_n},\qquad s>0.
\end{equation*}
All three inequalities have the same equality case. For $k=n$, the last inequality for all $s>0$ is equivalent to \eqref{eq:main}, as is seen by taking the right derivative at $s=0$.

\subsection{Main ideas of the proof}\label{subsec:ideas}
Although we can give a unified proof of the generalized PPW conjecture for all $n\geq2$, we believe that the independent proof in the plane is of fundamental importance.

The main difficulty in applying the Ashbaugh--Benguria trial functions \cite{AshbaughBenguria1992} to the sum of the eigenvalues is that the trial functions need not have equal $L^2$ norms. In the unified proof, we use optimal transport to prescribe all their norms and mutual inner products at once. The existence of the transport map follows from Brenier's theorem \cite{Br} in the form proved by McCann \cite{Mc}. The regularity results of Figalli and Jhaveri \cite[Theorems~1.6 and 1.7]{FJ} allow us to estimate the Dirichlet integrals in the target coordinates.

Normalize $\lambda_1(\Omega)=\lambda_1(\B^n)$. Let $\zeta$ be the positive normalized first eigenfunction of $\B^n$. We choose a basis of the second eigenspace of $\B^n$ of the form $\zeta(y)g(r)\theta_i$, $1\leq i\leq n$, where $y=r\theta$. We fix the normalization by requiring $g(1)=1$. In a new radial coordinate $z=s(r)\theta$, write
\begin{equation*}
    \rho(z)\dd z=\zeta(y)^2\dd y,\qquad \mathbf P(z)=\bigl(P_1(z),\ldots,P_n(z)\bigr)=g(r)\theta.
\end{equation*}
Using symmetry and a divergence-free tensor associated with the first two eigenspaces of the ball, we obtain
\begin{equation*}
    \int_{\mathcal B}P_i\rho\dd z=0,\qquad
    \int_{\mathcal B}P_i P_k\rho\dd z=\frac{1}{nK_n}\delta_{ik},
    \qquad \mathcal B=\{z\in\R^n:|z|<s(1)\}.
\end{equation*}

Let $\widetilde u$ be a smooth positive approximation of the zero extension of the normalized first eigenfunction $u_1$ with $\|\widetilde u\|_{L^2(\R^n)}=1$. There exists a convex function $\varphi$ such that
\begin{equation*}
    \mathcal T=\nabla\varphi,\qquad
    \mathcal T_\#\bigl(\widetilde u^2\dd X\bigr)=\rho\dd z.
\end{equation*}
This transport preserves the moment identities above. The functions $h_i=\widetilde u P_i(\mathcal T)$ are then orthogonal to $\widetilde u$ and have Gram matrix $\frac{1}{nK_n}\Id$. Thus, by passage to the limit and the variational principle for the sum of eigenvalues, it suffices to prove
\begin{equation*}
    \sum_{i=1}^n\int_{\R^n}|\nabla h_i|^2\dd X\leq\int_{\R^n}|\nabla \widetilde u|^2\dd X.
\end{equation*}

The moment identities hold for every increasing radial change of coordinates. The energy estimate, however, depends on this choice. We use the same divergence-free tensor to determine $s$. For this choice of $s$, the target density $\rho$ vanishes at the boundary of $\mathcal B$, while the source measure has unbounded support. Once we verify that both measures are locally doubling, the theorems of Figalli~and~Jhaveri~\cite[Theorems~1.6 and 1.7]{FJ} imply that $\mathcal T$ is a smooth diffeomorphism of $\R^n$ onto $\mathcal B$. We differentiate the transport potential in the source variables and integrate a weighted divergence identity in the target variables. To complete the squares we compose the transport with the inverse radial map and use the fact that this composition is the identity for the model ball. The remaining terms measure the deviation of the derivative of the transport from the radial form attained on a ball. Their coefficients are controlled by differential inequalities for the two adjacent Bessel orders. The strict signs of these coefficients also yield the characterization of equality.

In the independent planar proof, we allow the two masses $M_i=\int_\Omega P_i^2u_1^2\dd x$, $i=1,2$, to be unequal. After rescaling $\Omega$ so that $\lambda_1(\Omega)=\jzd$, we vary the two comparison gaps in opposite directions while keeping their sum fixed. For each $q\in\bigl[0,K_2/(1+K_2)\bigr]$, we construct multipliers $P_1,P_2$ with $M_1,M_2>0$ such that
\begin{equation}\label{eq:intro-comparison}
    \bigl(\lambda_2(\Omega)-\jod+\jdiff q\bigr)M_1+\bigl(\lambda_3(\Omega)-\jod-\jdiff q\bigr)M_2\leq0,
\end{equation}
with strict inequality for $q>0$. Taking $q=0$ gives $\lambda_2(\Omega)\leq\jod$. If $\lambda_2(\Omega)+\lambda_3(\Omega)\geq2\jod$, the nodal-domain estimate $\lambda_3(\Omega)\leq K_2\lambda_2(\Omega)$ \cite{AshbaughBenguria1993Nodal} ensures that
\begin{equation*}
    q=\frac{\jod-\lambda_2(\Omega)}{\jdiff}\in\Bigl[0,\qmax\Bigr].
\end{equation*}
This choice cancels the first coefficient in \eqref{eq:intro-comparison} and leaves $\bigl(\lambda_2(\Omega)+\lambda_3(\Omega)-2\jod\bigr)M_2\leq0$. Thus $q=0$ and $\lambda_2(\Omega)=\lambda_3(\Omega)=\jod$.

To prove \eqref{eq:intro-comparison}, we deform the two Ashbaugh--Benguria trial functions in opposite directions by an anisotropic change of coordinates. We choose the center and the axes simultaneously by the Borsuk--Ulam theorem. Motivated by the estimates of Li, Tang, and Zhang \cite[Proposition~4.3]{LiTangZhang2026} and Song and Zhang \cite[Proposition~3.2]{SongZhang2026}, we complete the square to reduce the energy estimate to a pointwise inequality on the disk. The deformation cancels the terms linear in $q$. The fourth-order zero of the radial weight at the boundary suggests a correction involving the symmetric factor $t^5(1-t)^5$, where $t$ is the squared radius.

The paper is organized as follows.
In \Cref{sec:prelim}, we establish the orthogonality of the transported trial functions.
In \Cref{sec:ball}, we give a unified proof of \cref{thm:main} for all $n\geq2$, assuming an energy estimate.
\Cref{sec:completion} reduces this estimate to a radial comparison, which we prove in \Cref{sec:radial}.
In Appendix~\ref{sec:centering}, we choose the center and the coordinate axes for the planar trial functions. Appendix~\ref{sec:planar} gives the independent proof in the plane.

\section{Trial functions and orthogonality}\label{sec:prelim}
In this section, we use a transport map to construct $n$ mutually orthogonal trial functions of equal $L^2$ norm, each orthogonal to a prescribed function.

\begin{lemma}\label{lem:transport-centering}
    Let $\widetilde u\in L^2(\R^n)$ be real-valued with $\|\widetilde u\|_{L^2(\R^n)}=1$ and let $\rho$ be a probability density on a ball $\mathcal B$ centered at the origin. Suppose that $\mathbf P=(P_1,\ldots,P_n)\in L^2(\mathcal B,\rho\dd z;\R^n)$ satisfies
    \begin{equation}\label{eq:model-moments}
        \int_{\mathcal B}P_i(z)\rho(z)\dd z=0,\qquad
        \int_{\mathcal B}P_i(z)P_k(z)\rho(z)\dd z=c\,\delta_{ik},
        \qquad 1\leq i,k\leq n,
    \end{equation}
    for some $c>0$. Then there exists a convex function $\varphi$ such that the map $\mathcal T=\nabla\varphi$ satisfies
    \begin{equation}\label{eq:transport-push}
        \mathcal T_\#\bigl(\widetilde u^2\dd X\bigr)=\rho\dd z.
    \end{equation}
    In particular, the functions $h_i(X)=\widetilde u(X)P_i(\mathcal T(X))$, $1\leq i\leq n$, satisfy
    \begin{equation}\label{eq:transport-gram}
        \int_{\R^n}\widetilde u h_i\dd X=0,\qquad
        \int_{\R^n}h_i h_k\dd X=c\,\delta_{ik}.
    \end{equation}
\end{lemma}
\begin{proof}
    Since $\widetilde u^2\dd X$ is an absolutely continuous probability measure, Brenier's theorem \cite{Br} in the form of McCann's Main Theorem \cite[p.~310]{Mc} gives a convex potential $\varphi$ satisfying \eqref{eq:transport-push}. More precisely,
    \begin{equation*}
        \int_{\R^n}F(\mathcal T(X))\widetilde u(X)^2\dd X
        =\int_{\mathcal B}F(z)\rho(z)\dd z
    \end{equation*}
    for every $F\in L^1(\mathcal B,\rho\dd z)$. Taking $F=P_i$ and $F=P_i P_k$ in turn and using \eqref{eq:model-moments}, we obtain \eqref{eq:transport-gram}. Here and below, we set $h_i=0$ on $\{\widetilde u=0\}$.
\end{proof}

In our application, $\rho$ is radial and $\mathbf P(z)$ is a radial multiple of $z$. By reflection in the coordinate hyperplanes and permutation of the coordinates, \eqref{eq:model-moments} holds with
\begin{equation*}
    c=\frac1n\int_{\mathcal B}|\mathbf P(z)|^2\rho(z)\dd z
\end{equation*}
provided $\mathbf P$ is nonzero in $L^2(\mathcal B,\rho\dd z;\R^n)$. Thus transporting the measure fixes both the center of mass of the multipliers and their Gram matrix. The choice of the radial coordinate, which affects the energy of the trial functions, will be made in \Cref{sec:ball}.

\section{The generalized Payne--P\'olya--Weinberger conjecture in all dimensions}\label{sec:ball}
In this section, we give a unified proof of \cref{thm:main} for all $n\geq2$. After recalling the variational principle, we introduce a radial coordinate on the unit ball and apply \cref{lem:transport-centering} to the quotients of the corresponding eigenfunctions. We then derive an identity for the sum of the Dirichlet integrals of the trial functions. The estimate for this sum will be proved in \Cref{sec:completion}.

\begin{theorem}\label{thm:highdim}
    Let $\Omega\subset\R^n$, $n\geq2$, be a bounded connected open set. Then
    \begin{equation}\label{eq:highdim-main}
        \frac{\lambda_2(\Omega)+\cdots+\lambda_{n+1}(\Omega)}{\lambda_1(\Omega)}\leq n\,\jration.
    \end{equation}
    Equality holds if and only if there exists an open ball $B\subset\R^n$ such that $\capH(\Omega\mathbin{\triangle}B)=0$.
\end{theorem}

\subsection{Variational preliminaries}\label{subsec:variational}
We work with real-valued functions and identify each $u\in H^1_0(\Omega)$ with its zero extension to $\R^n$. For any ball $B$ containing $\overline\Omega$, zero extension maps $H^1_0(\Omega)$ isometrically into $H^1_0(B)$. Thus Rellich's theorem on $B$ gives the compact embedding $H^1_0(\Omega)\hookrightarrow L^2(\Omega)$ without any regularity assumption on $\partial\Omega$.

Let $\{u_i\}_{i\geq1}$ be an orthonormal basis of $L^2(\Omega)$ consisting of Dirichlet eigenfunctions corresponding to $\bigl\{\lambda_i(\Omega)\bigr\}_{i\geq1}$. Since $\Omega$ is connected, $\lambda_1(\Omega)$ is simple and we may choose $u_1>0$ in $\Omega$. For each $i\geq0$, the Rayleigh--Ritz principle gives
\begin{equation}\label{eq:minmax}
    \lambda_{i+1}(\Omega)=\min_{\substack{0\ne v\in H^1_0(\Omega)\\v\perp\Span\{u_1,\ldots,u_i\}}}
    \frac{\int_\Omega|\nabla v|^2\dd x}{\int_\Omega v^2\dd x},
\end{equation}
where orthogonality is in $L^2(\Omega)$. For $i=0$, there is no orthogonality constraint.

We record an observation for the characterization of equality.
If $\Omega\subset B$ for a ball $B$ and $\lambda_1(\Omega)=\lambda_1(B)$, then
$\capH(B\setminus\Omega)=0$. Indeed, the zero extension of $u_1$ minimizes
the Rayleigh quotient on $B$, so it has a continuous representative $f>0$ in $B$.
Given $\eps>0$, choose $f_j\in C_c^\infty(\Omega)$ with
$\|f-f_j\|_{H^1(\R^n)}<\eps 2^{-j}$, $j\geq1$. Then
$\sum_j|f-f_j|$ has $H^1$ norm at most $\eps$ and is admissible in
\eqref{eq:intro-capacity} for $B\setminus\Omega$. Indeed, the partial sums $S_k$ are continuous on $B$ and diverge at every point of
$B\setminus\Omega$. The open set $\bigcup_k\{x\in B:S_k(x)>1\}$ thus contains
$B\setminus\Omega$.

Conversely, whenever $\capH(\Omega\triangle B)=0$, the two domains are isospectral.
To see the equality of their Sobolev spaces directly, take $\phi\in C_c^\infty(\Omega)$.
By \eqref{eq:intro-capacity} and truncation, there exist $\theta_j\to0$ in $H^1(\R^n)$
with $\theta_j=1$ a.e.\ near $\Omega\triangle B$. Thus $(1-\theta_j)\phi\to\phi$
in $H^1(\R^n)$, and each product has compact support in $B$, so it belongs to
$H^1_0(B)$ by mollification. Density and symmetry give $H^1_0(\Omega)=H^1_0(B)$
after zero extension, and \eqref{eq:minmax} applies.

For $\mu\in\R$ and $v\in H^1(\R^n)$, we define the shifted Dirichlet quadratic form
\begin{equation}\label{eq:energy}
    \E_\mu(v):=\int_{\R^n}\bigl(|\nabla v|^2-\mu v^2\bigr)\dd x,
\end{equation}
where $\dd x$ denotes $n$-dimensional Lebesgue measure.

We write $\E(v)=\E_0(v)$ for the Dirichlet integral. We shall use the following variational principle for the sum of eigenvalues.
\begin{lemma}\label{lem:trace}
    Suppose that $h_1,\ldots,h_n\in H^1_0(\Omega)$ and that for some $c>0$,
    \begin{equation*}
        \int_\Omega u_1 h_i\dd X=0,\qquad
        \int_\Omega h_i h_k\dd X=c\,\delta_{ik},
        \qquad 1\leq i,k\leq n.
    \end{equation*}
    Then
    \begin{equation}\label{eq:trace-min}
        c\sum_{i=1}^n\lambda_{i+1}(\Omega)\leq\sum_{i=1}^n\E(h_i).
    \end{equation}
    If equality holds, each $h_i$ is a linear combination of Dirichlet eigenfunctions with eigenvalues at most $\lambda_{n+1}(\Omega)$.
\end{lemma}
\begin{proof}
    Let $d_j$ denote the squared norm of the orthogonal projection of $u_j$ onto $\Span\{h_1,\ldots,h_n\}$. Since $\{h_i/\sqrt c\}_{i=1}^n$ is orthonormal, we have
    \begin{equation*}
        d_j=\frac1c\sum_{i=1}^n\left|\int_\Omega u_j h_i\dd X\right|^2,\qquad
        d_1=0,\qquad 0\leq d_j\leq1,\qquad \sum_{j=2}^\infty d_j=n.
    \end{equation*}
    Expanding each $h_i$ in the Dirichlet eigenbasis, we obtain
    \begin{equation*}
        \begin{aligned}
            \frac1c\sum_{i=1}^n\E(h_i)-\sum_{j=2}^{n+1}\lambda_j(\Omega)
            &=\sum_{j=2}^{n+1}\bigl(\lambda_{n+1}(\Omega)-\lambda_j(\Omega)\bigr)(1-d_j)\\
            &\quad+\sum_{j=n+2}^\infty\bigl(\lambda_j(\Omega)-\lambda_{n+1}(\Omega)\bigr)d_j\geq0.
        \end{aligned}
    \end{equation*}
    Equality implies $d_j=0$ whenever $\lambda_j(\Omega)>\lambda_{n+1}(\Omega)$, which proves the last assertion.
\end{proof}

Throughout this section and the next two sections, we write $A_m:=\lambda_1(\B^m)=j_{m/2-1,1}^2$. In particular, $\lambda_2(\B^n)=A_{n+2}$ and $K_n=A_{n+2}/A_n$. Set
\begin{equation*}
    d:=A_{n+2}-A_n=\lambda_2(\B^n)-\lambda_1(\B^n),\qquad N:=n-1,\qquad \Delta_n:=d-N.
\end{equation*}
Since \eqref{eq:highdim-main} is invariant under dilations, we may assume that $\lambda_1(\Omega)=A_n$. We take $\|u_1\|_{L^2(\Omega)}=1$.

\subsection{The first two eigenspaces of the ball}
For $y=r\theta\in\B^n$, set $t=r^2$ and $v=1-t$. For $m=n,n+2$, let $Z_m$ be the solution, regular at $v=1$, of
\begin{equation}\label{eq:ballmodes}
    4tZ_m''-2mZ_m'+A_m Z_m=0,\qquad Z_m(0)=0,\qquad Z_m'(0)=1.
\end{equation}
Here and below, primes on $Z_m$ denote differentiation with respect to $v$. Set $Z:=Z_n$ and $V:=Z_{n+2}$. The first eigenspace of $\B^n$ is spanned by $Z(v)$, and the second by $y_iV(v)$, $1\leq i\leq n$. Indeed, the contribution of a spherical harmonic of degree $k$ to the radial equation is $k(k+n-2)/r^2$. Factoring out $r^k$ gives the radial equation in dimension $n+2k$. The lowest eigenvalue in each sector is strictly increasing in $k$ by the variational principle, and $A_{n+2}<j_{n/2-1,2}^2$ by the interlacing of Bessel zeros.

Choose $c_0>0$ so that $\zeta(y):=c_0Z(v)$ has unit $L^2(\B^n)$ norm. Set
\begin{equation*}
    \zeta_i(y):=c_0 y_i V(v),\qquad G(v):=\frac{V(v)}{Z(v)},\qquad
    g(r):=rG(1-r^2).
\end{equation*}
Then $G(0)=1$ by continuity and $\zeta_i/\zeta=g(r)\theta_i$. Subtracting the radial equations for the two eigenfunctions after cross multiplication, we obtain
\begin{equation}\label{eq:wronskian}
    \partial_r\bigl(r^N\zeta^2\partial_r g\bigr)
    =r^N\zeta^2g\left(\frac{N}{r^2}-d\right).
\end{equation}
Since $g>0$ in $(0,1)$ and $r^N\zeta^2\partial_r g$ vanishes at both endpoints, the right-hand side changes sign exactly once, from positive to negative. Thus $\Delta_n>0$ and $\partial_r g>0$ for $0<r<1$. In particular, $g$ increases from zero to one. Using $\zeta=2c_0(1-r)+O((1-r)^2)$ and integrating \eqref{eq:wronskian} from $r$ to $1$ gives
\begin{equation}\label{eq:g-boundary}
    1-g(r)^2=\frac{\Delta_n}{12}(1-r^2)^2+O\bigl((1-r^2)^3\bigr).
\end{equation}

For $\nu\geq0$ and $k\geq2$, set $a_{\nu,k}=j_{\nu,k}^2/j_{\nu,1}^2$. With $\nu=m/2-1$, the function $Z_m(1-t)$ is proportional to $t^{-\nu/2}J_\nu(j_{\nu,1}\sqrt t)$. Logarithmic differentiation of the Bessel product formula \cite[(10.21.15)]{DLMF} gives
\begin{equation}\label{eq:poles}
    \frac{2Z_m'(v)}{Z_m(v)}=\frac{2}{v}+2\sum_{k\geq2}\frac{1}{a_{\nu,k}-t}.
\end{equation}
The series and all its derivatives converge locally uniformly away from the poles.

\begin{lemma}\label{lem:profiles}
    For $\nu=n/2-1$, we have $a_{\nu+1,k}<a_{\nu,k}$ for every $k\geq2$. Let
    \begin{equation*}
        U(t):=\frac{2Z'(1-t)}{Z(1-t)},\qquad
        w(t):=\frac{2G'(1-t)}{G(1-t)},\qquad
        P(t):=\frac{r\partial_r g}{g}=1-tw(t).
    \end{equation*}
    Then $w(1)=1$ and $w^{(k)}(t)>0$ for every $k\geq0$ and $t\in[0,1]$. In particular, $1-t<P(t)<1$ for $0<t<1$.
\end{lemma}
\begin{proof}
    The ordering of the normalized zeros is due to Ashbaugh and Benguria \cite[Theorem~3.1]{AshbaughBenguria1992}. Here it follows directly from \eqref{eq:wronskian} and Sturm comparison. The coefficient in the equation for $\sqrt r\,J_\nu(j_{\nu,1}r)$ is $j_{\nu,1}^2+(1/4-\nu^2)/r^2$. Increasing the order from $\nu$ to $\nu+1$ increases this coefficient by $d-N/r^2>0$ for $r\geq1$. Comparing the successive zeros starting from the common zero at $r=1$ proves the assertion. By \eqref{eq:poles},
    \begin{equation}\label{eq:positivepoles}
        w(t)=2\sum_{k\geq2}\int_{a_{\nu+1,k}}^{a_{\nu,k}}\frac{\dd z}{(z-t)^2},
    \end{equation}
    which gives the positivity of $w$ and its derivatives. Finally, \eqref{eq:ballmodes} yields $Z_m(v)=v+mv^2/4+O(v^3)$ near $v=0$, and hence $w(1)=1$.
\end{proof}

\subsection{A radial coordinate determined by the eigenfunctions}
We next choose the radial coordinate in which the transport will be performed. Let
\begin{equation*}
    \mathcal R:=r\partial_r,\qquad
    T_0:=\zeta^2(1-g^2),\qquad H_0:=\mathcal R\log T_0,\qquad
    Y:=\frac{g^2}{1-g^2}.
\end{equation*}
Consider the radially symmetric tensor
\begin{equation*}
    \mathcal R_0:=4\left(\nabla\zeta\otimes\nabla\zeta
    -\sum_{i=1}^n\nabla\zeta_i\otimes\nabla\zeta_i\right)-\nabla^2T_0.
\end{equation*}
If $-\Delta f=\mu f$, then
\begin{equation*}
    \Div\bigl(4\nabla f\otimes\nabla f-\nabla^2(f^2)\bigr)
    =2\bigl((\Delta f)\nabla f-f\nabla\Delta f\bigr)=0.
\end{equation*}
Since $T_0=\zeta^2-\sum_{i=1}^n\zeta_i^2$, this gives $\Div\mathcal R_0=0$. Denote by $R_t$ and $R_r$ the tangential and radial eigenvalues of $\mathcal R_0$, respectively. Differentiating $\zeta_i=\zeta g\theta_i$ in these directions yields
\begin{equation}\label{eq:radial-stress}
    \begin{aligned}
        R_t&=\frac{T_0}{r^2}(-H_0-4Y),\\
        R_r&=\frac{T_0}{r^2}\left(H_0-\mathcal R H_0-4\frac{(\mathcal R g)^2}{(1-g^2)^2}\right),\\
        \partial_r(r^N R_r)&=N r^{N-1}R_t,
    \end{aligned}
\end{equation}
where the last identity follows from $\Div\mathcal R_0=0$.

We claim that $R_r>0$ for $0<r<1$. Indeed, with $F=G(v)^{-2}-t$, the first identity in \eqref{eq:radial-stress} gives
\begin{equation*}
    R_t=2c_0^2V^2(UF-1-tw).
\end{equation*}
By \eqref{eq:g-boundary}, $F$ has a double zero at $v=0$. Moreover,
\begin{equation*}
    \frac{\partial^2F}{\partial v^2}=G^{-2}\bigl(w^2+\partial_t w\bigr)>0
\end{equation*}
by \cref{lem:profiles}. Thus $F/v$ is strictly increasing in $v$. The same holds for $vU$ by \eqref{eq:poles}, whereas $tw$ is decreasing in $v$. Hence $UF-1-tw$ is strictly decreasing in $r$. Now $r^N R_r$ vanishes at $r=0$ by smoothness and at $r=1$ by \eqref{eq:g-boundary} and $\partial_\nu\zeta_i=y_i\partial_\nu\zeta$ on $\partial\B^n$. Consequently, $\partial_r(r^N R_r)$ changes sign exactly once, from positive to negative. This proves the claim.

We can now define $s=s(r)$ by
\begin{equation}\label{eq:chartchoice}
    \beta:=\frac{r^2R_r}{NT_0},\qquad
    x:=1+\beta=\frac{s}{r\partial_r s},\qquad
    \lim_{r\to0^+}\frac{s(r)}{r}=1.
\end{equation}
In fact, $\beta$ is smooth and even near zero, with $\beta=O(r^2)$, and
\begin{equation*}
    s(r)=r\exp\left(\int_0^r\left(\frac{1}{x(a)}-1\right)\frac{\dd a}{a}\right).
\end{equation*}
As $r\to1^-$, \eqref{eq:g-boundary} and \eqref{eq:radial-stress} give
\begin{equation*}
    R_t=-4c_0^2 v^2+O(v^3),\qquad R_r=\frac{2Nc_0^2}{3}v^3+O(v^4),\qquad
    T_0=\frac{c_0^2\Delta_n}{12}v^4+O(v^5).
\end{equation*}
It follows that $x=8/(\Delta_n v)+O(1)$ and $1/x$ extends smoothly to $r=1$ with a simple zero there. Thus $s$ is smooth on $[0,1]$, odd at zero and satisfies
\begin{equation*}
    s'(r)>0\quad(0\leq r<1),\qquad s'(1)=0,\qquad s''(1)<0.
\end{equation*}

\subsection{The target measure and the trial multipliers}
Let $\Sigma=s(1)$, $\mathcal B=\{z\in\R^n:|z|<\Sigma\}$ and $z=s(r)\theta$. Under the change of variables $y=r\theta\mapsto z=s(r)\theta$, define
\begin{equation}\label{eq:chart}
    \rho(z)\dd z=\zeta(y)^2\dd y,\qquad \mathbf P(z)=g(r)\theta,\qquad
    \tau=1-|\mathbf P|^2=1-tG^2,\qquad T=\rho\tau.
\end{equation}
Thus $\rho=\zeta^2x(r/s)^n$, and $\mathbf P$ is a smooth diffeomorphism of $\mathcal B$ onto $\B^n$ since $g'(r)>0$ for $0\leq r<1$. At the origin we take the smooth extensions. With $d_0=\Sigma-s$, we have
\begin{equation}\label{eq:densities}
    \rho\asymp d_0^{1/2},\qquad \tau\asymp d_0,\qquad T\asymp d_0^{3/2}\qquad\text{as }s\to\Sigma^-.
\end{equation}
Indeed, $d_0$ is the product of $(1-r)^2$ and a smooth positive factor. By \eqref{eq:g-boundary} and \eqref{eq:chartchoice}, the quotients in \eqref{eq:densities} are smooth positive functions of $\sqrt{d_0}$ up to the boundary. In particular, $\mathbf P$ is Lipschitz and the radial and tangential eigenvalues of $\nabla^2(-\log\rho)$ are asymptotic to $1/(2d_0^2)$ and $1/(2s d_0)$, respectively. Thus $\nabla^2(-\log\rho)\geq c\Id$ in a collar of $\partial\mathcal B$ for some $c>0$.

We claim that
\begin{equation}\label{eq:otmoments}
    \int_{\mathcal B}\mathbf P\rho\dd z=0,\qquad
    \int_{\mathcal B}P_i P_j\rho\dd z=\frac{1}{nK_n}\delta_{ij}.
\end{equation}
By symmetry it suffices to compute the trace of the second moment. Since $\Div\mathcal R_0=0$ and $R_r=\partial_\nu T_0=0$ on $\partial\B^n$, the divergence theorem and the eigenfunction equations give
\begin{equation*}
    0=\int_{\B^n}\Div(\mathcal R_0 y)\dd y
    =\int_{\B^n}\tr\mathcal R_0\dd y
    =4\left(A_n-A_{n+2}\sum_i\int_{\B^n}\zeta_i^2\dd y\right).
\end{equation*}
Thus $\int_{\mathcal B}|\mathbf P|^2\rho\dd z=\sum_i\int_{\B^n}\zeta_i^2\dd y=1/K_n$ by \eqref{eq:chart}, proving \eqref{eq:otmoments}.

For the energy comparison we shall need the two tensors
\begin{equation}\label{eq:metric}
    \mathfrak g:=\frac{(D_z\mathbf P)^{\mathsf T}D_z\mathbf P}{\tau}
    +\frac{\nabla\tau\otimes\nabla\tau}{4\tau^2},\qquad
    S:=-\nabla^2\log T-4\mathfrak g,
\end{equation}
where the derivatives are taken with respect to $z$. A dot denotes $s\partial_s=x\mathcal R$. Let
\begin{equation*}
    h_T:=s\partial_s\log T,\qquad S_r:=s^2\theta^{\mathsf T}S\theta,\qquad
    S_t:=s^2 e^{\mathsf T}S e\quad(e\perp\theta,\ |e|=1).
\end{equation*}
Regarding $g$ as a function of $s$, we obtain
\begin{equation}\label{eq:otS}
    S_t=-h_T-4Y,\qquad
    S_r=h_T-\dot h_T-\frac{4\dot g^2}{(1-g^2)^2}.
\end{equation}
By \eqref{eq:radial-stress}, \eqref{eq:chartchoice} and $T=T_0x(r/s)^n$, we have
\begin{equation}\label{eq:beta-transport}
    \mathcal R\beta+(n-3+H_0)\beta=-H_0-4Y,\qquad
    h_T=xH_0+n\beta+\mathcal R\beta.
\end{equation}
Setting $\mathcal A:=\beta+\mathcal R\beta$ and substituting \eqref{eq:beta-transport} into \eqref{eq:otS}, we conclude that
\begin{equation}\label{eq:sr}
    \begin{aligned}
        S_t&=-3\beta,\qquad h_T=3\beta-4Y,\\
        S_r+\dot{\mathcal A}+(h_T-1)\mathcal A-\mathcal A^2
        &=N\bigl(x^2\beta+x\beta-\mathcal R\beta\bigr).
    \end{aligned}
\end{equation}
To see the last identity, put $H=h_T-\mathcal A=xH_0+N\beta$.
By \eqref{eq:radial-stress}, its left side is
\begin{equation*}
   (1+\mathcal A)H-\dot H-\frac{4\dot g^2}{(1-g^2)^2}
   =x^2r^2R_r/T_0+N(x\beta-\mathcal R\beta).
\end{equation*}
Now use \eqref{eq:chartchoice}. In fact, the identity $S_t=-3\beta$ determines our choice of $s$. It is equivalent to the first equation in \eqref{eq:beta-transport}, whose homogeneous solutions are multiples of $r^{3-n}/T_0$. The condition $\beta=O(r^2)$ at zero singles out the solution in \eqref{eq:chartchoice}.

\subsection{Regularity of the transport map}\label{sec:ot}
We use $X$ for the variable in $\R^n$ and $z$ for the variable in $\mathcal B$. The regularity of the Brenier--McCann map \cite{Br,Mc} in the next lemma is needed only for smooth approximations of $u_1$.

\begin{lemma}\label{lem:smoothmap}
    Let $\widetilde u\in C^\infty(\R^n)$ be positive with $\int_{\R^n}\widetilde u^2\dd X=1$ and equal to a positive constant times $e^{-|X|^2}$ outside a compact set. Let $\varphi$ be a convex function satisfying
    \begin{equation*}
        (\nabla\varphi)_\#(\widetilde u^2\dd X)=\rho\dd z.
    \end{equation*}
    Then $\nabla\varphi$ is a smooth diffeomorphism of $\R^n$ onto $\mathcal B$. Moreover, $\nabla^2\varphi$ is bounded on $\R^n$, with a bound depending on $\widetilde u$.
\end{lemma}
\begin{proof}
    We first verify the local doubling condition of Figalli and Jhaveri \cite[Definition~1.1]{FJ}. For every fixed ball, each of the two measures $\mu$ must satisfy $\mu(E)\leq C\mu(\tfrac12 E)$ for every ellipsoid $E$ contained in the ball and centered in the support of $\mu$, where the dilation fixes the center of $E$. For $\widetilde u^2\dd X$ this follows from the upper and lower bounds of $\widetilde u$ on the closed ball. For $\rho\dd z$, write $z_0\in\overline{\mathcal B}$ for the center of $E$. Since
    \begin{equation*}
        \Sigma-\left|\frac{z+z_0}{2}\right|\geq\frac{\Sigma-|z|}{2},\qquad z\in E\cap\mathcal B,
    \end{equation*}
    the map $z\mapsto(z+z_0)/2$ sends $E\cap\mathcal B$ into $\tfrac12 E\cap\mathcal B$. By \eqref{eq:densities} and positivity in the interior, $\rho(z)\asymp(\Sigma-|z|)^{1/2}$ throughout $\mathcal B$. A change of variables therefore gives the desired bound.

    Both measures vanish on Lipschitz hypersurfaces. Since $\R^n$ and $\mathcal B$ are convex, Figalli and Jhaveri \cite[Theorem~1.6]{FJ} show that $\nabla\varphi$ is a homeomorphism of $\R^n$ onto $\mathcal B$. The densities are smooth and bounded above and below by positive constants on compact subsets of the respective open sets. Thus \cite[Theorem~1.7]{FJ} gives a smooth local diffeomorphism at every point, proving the first assertion.

    To prove the second assertion, we first observe that
    \begin{equation}\label{eq:gradient-infinity}
        \nabla\varphi(X)-\Sigma\frac{X}{|X|}\to0\qquad\text{as }|X|\to\infty.
    \end{equation}
    Indeed, along any sequence on which $\nabla\varphi(X)\to z_*$ and $X/|X|\to e$, monotonicity of $\nabla\varphi$ gives $e\cdot(z_*-\nabla\varphi(X_0))\geq0$ for every fixed $X_0\in\R^n$. Surjectivity implies $z_*=\Sigma e$, proving \eqref{eq:gradient-infinity}.

    For $0<|b|\leq1$, the nonnegative second difference
    \begin{equation*}
        \varphi(X+b)+\varphi(X-b)-2\varphi(X)
    \end{equation*}
    tends to zero as $|X|\to\infty$ by \eqref{eq:gradient-infinity} and integration along the segment. At a maximum point $X$, set $z=\nabla\varphi(X)$ and $z_\pm=\nabla\varphi(X\pm b)$. Then
    \begin{equation*}
        z=\frac{z_++z_-}{2},\qquad 2\nabla^2\varphi(X)\geq \nabla^2\varphi(X+b)+\nabla^2\varphi(X-b).
    \end{equation*}
    By concavity and monotonicity of $\log\det$ and the Monge--Amp\`ere equation $\log\det\nabla^2\varphi=2\log \widetilde u-\log\rho(\nabla\varphi)$, we have
    \begin{equation*}
        \log\frac{\rho(z)^2}{\rho(z_+)\rho(z_-)}
        \leq 2\log\frac{\widetilde u(X)^2}{\widetilde u(X+b)\widetilde u(X-b)}
        \leq C|b|^2,
    \end{equation*}
    since $\nabla^2\log \widetilde u$ is bounded. For $|X|$ large enough, the segment joining $z_+$ and $z_-$ lies in the collar where $\nabla^2(-\log\rho)\geq c\Id$ by \eqref{eq:gradient-infinity}, uniformly for $|b|\leq1$. Thus $|z_+-z_-|\leq C'|b|$. By convexity, the maximum of the second difference is at most $b\cdot(z_+-z_-)\leq C'|b|^2$. If the maximum is attained in a fixed ball, the same estimate follows from the local bound for $\nabla^2\varphi$ on a larger ball. Letting $|b|\to0$ along each direction proves the assertion.
\end{proof}

\subsection{An identity for the Dirichlet integrals}
Let $\widetilde u,\varphi$ be as in \cref{lem:smoothmap}. At corresponding points $z=\nabla\varphi(X)$ write
\begin{equation*}
    D(z)=\nabla^2\varphi(X),\qquad c_k=De_k,\qquad
    H^{(k)}(z)=\partial_{X_k}\nabla^2\varphi(X),\qquad H=\nabla^3\varphi(X).
\end{equation*}
The axes $e_k$ are fixed and orthonormal. By symmetry of $H$,
\begin{equation*}
    (D_zc_k)D=\partial_{c_k}D=H^{(k)},\qquad
    \mathcal K_D(H):=\sum_k\tr\bigl((D_zc_k)^2\bigr)
    =\sum_k|D^{-1/2}H^{(k)}D^{-1/2}|^2,
\end{equation*}
where $|\cdot|$ is the Hilbert--Schmidt norm. In particular, $\mathcal K_D(H)$ is nonnegative and independent of the axes.

For a smooth vector field $a$ and positive weight $W$ put
$L_W(a)=\Div a+a\cdot\nabla\log W$ and $J_W(a)=aL_W(a)-(D_za)a$.
Write $L_k=L_T(c_k)$ and $F_0=T\sum_k J_T(c_k)$.

\begin{proposition}\label{prop:otidentity}
    The functions $h_i=\widetilde u P_i(\nabla\varphi)$, $1\leq i\leq n$, belong to $H^1(\R^n)$.
    The density $\mathcal L:=\sum_k(L_k^2-4\mathfrak g[c_k,c_k])$ satisfies
    \begin{equation}\label{eq:otidentity}
        \mathcal L=\mathcal K_D(H)+\tr(SD^2)+\frac{\Div F_0}{T}
    \end{equation}
    pointwise in $\mathcal B$. Moreover $L_k\in L^2(T\dd z)$ and
    \begin{equation}\label{eq:before-integration}
        4\left(\E(\widetilde u)-\sum_i\E(h_i)\right)=\int_{\mathcal B}T\mathcal L\dd z.
    \end{equation}
\end{proposition}
\begin{proof}
    The product rule and commutation of derivatives give
    \begin{equation}\label{eq:weighted-flux}
        \frac{\Div(WJ_W(a))}{W}=L_W(a)^2-\tr((D_za)^2)+\nabla^2\log W[a,a].
    \end{equation}
    Taking $W=T$ and summing over $a=c_k$ gives \eqref{eq:otidentity} by \eqref{eq:metric}.
    The Sobolev assertion follows from \cref{lem:smoothmap} and the boundedness and Lipschitz continuity of $\mathbf P$.
    Put $\widetilde w=\widetilde u\sqrt{\tau(z)}$. Since $\widetilde w^2=T(z)\det D$
    and $\partial_{X_k}\log\det D=\tr(H^{(k)}D^{-1})=\Div c_k$,
    we get $\partial_{X_k}\log\widetilde w^2=L_k$. Expanding the squares with $\tau=1-|\mathbf P|^2$ gives
    \begin{equation*}
        4\left(|\partial_{X_k}\widetilde u|^2-\sum_i|\partial_{X_k}h_i|^2\right)
        =\widetilde w^2\bigl(L_k^2-4\mathfrak g[c_k,c_k]\bigr).
    \end{equation*}
    Now use $\widetilde w^2\dd X=T\dd z$. Since $D$ is bounded and
    $|\mathfrak g|=O(d_0^{-2})$ near the boundary, \eqref{eq:densities} gives the asserted integrability and \eqref{eq:before-integration}.
\end{proof}

\subsection{Proof of the eigenvalue inequality and characterization of equality}\label{sec:rigidity}
By \cref{lem:radial,prop:completion},
\begin{equation}\label{eq:transport-bound}
    \sum_{i=1}^n\E(h_i)\leq\E(\widetilde u).
\end{equation}
We now prove \cref{thm:highdim} assuming these two results. For the characterization of equality we shall use the stronger estimate \eqref{eq:nullfinal}.

\begin{proof}[Proof of \cref{thm:highdim}]
    \noindent\textbf{Step 1. Construction of the trial functions.}\quad
    Choose a sequence $\{\widetilde u_j\}_{j\geq1}$ as in \cref{lem:smoothmap} converging to the zero extension of $u_1$ in $H^1(\R^n)$. Indeed, we can mollify the zero extension, add a positive multiple of $e^{-|X|^2}$ tending to zero and normalize in $L^2(\R^n)$. Applying \cref{lem:transport-centering} with the moments in \eqref{eq:otmoments}, we obtain convex functions $\varphi_j$. The corresponding transport maps and trial functions are given by
    \begin{equation*}
        \mathcal T_j:=\nabla\varphi_j,\qquad
        (\mathcal T_j)_\#(\widetilde u_j^2\dd X)=\rho\dd z,\qquad h_{i,j}:=\widetilde u_j P_i(\mathcal T_j).
    \end{equation*}
    By \eqref{eq:transport-gram},
    \begin{equation*}
        \int_{\R^n}\widetilde u_j h_{i,j}\dd X=0,\qquad
        \int_{\R^n}h_{i,j}h_{k,j}\dd X=\frac{1}{nK_n}\delta_{ik}.
    \end{equation*}
    By \eqref{eq:transport-bound} and $|\mathbf P|<1$,
    \begin{equation*}
        \sum_{i=1}^n\E(h_{i,j})\leq\E(\widetilde u_j),\qquad \sum_{i=1}^n h_{i,j}^2\leq \widetilde u_j^2.
    \end{equation*}
    Since $\widetilde u_j\to u_1$ in $L^2(\R^n)$, the $L^2$ norms of the $h_{i,j}$ outside a sufficiently large ball are uniformly small. By local compactness, after passing to a subsequence we have
    \begin{equation*}
        h_{i,j}\rightharpoonup h_i\quad\text{in }H^1(\R^n),\qquad
        h_{i,j}\to h_i\quad\text{in }L^2(\R^n)\text{ and a.e.}
    \end{equation*}
    Thus $\sum_i h_i^2\leq u_1^2$ a.e. and $\sum_i\E(h_i)\leq A_n$.

    To see that $h_i\in H^1_0(\Omega)$, take nonnegative compactly supported approximations $u_k^*\in H^1_0(\Omega)$ converging to $u_1$ in $H^1(\R^n)$. The truncations
    \begin{equation*}
        \max\{-u_k^*,\min\{h_i,u_k^*\}\}
    \end{equation*}
    have compact support in $\Omega$ and converge to $h_i$ in $H^1(\R^n)$ by continuity of the positive part in $H^1$ and $|h_i|\leq u_1$. Hence $h_i\in H^1_0(\Omega)$. Passing to the limit in the orthogonality relations gives
    \begin{equation*}
        \int_\Omega u_1 h_i\dd X=0,\qquad \int_\Omega h_i h_k\dd X=\frac{1}{nK_n}\delta_{ik}.
    \end{equation*}
    It follows from \cref{lem:trace} that
    \begin{equation}\label{eq:transport-trace}
        \frac{1}{nK_n}\sum_{i=1}^n\lambda_{i+1}(\Omega)
        \leq\sum_{i=1}^n\E(h_i)\leq A_n.
    \end{equation}
    This proves \eqref{eq:highdim-main} under the normalization $\lambda_1(\Omega)=A_n$.

    \medskip
    \noindent\textbf{Step 2. Strong convergence in the equality case.}\quad
    Suppose that equality holds in \eqref{eq:highdim-main}. By \eqref{eq:transport-trace}, weak lower semicontinuity and \eqref{eq:transport-bound},
    \begin{equation}\label{eq:nodefect}
        A_n=\sum_i\E(h_i)
        \leq\liminf_j\sum_i\E(h_{i,j})
        \leq\limsup_j\sum_i\E(h_{i,j})
        \leq\lim_j\E(\widetilde u_j)=A_n.
    \end{equation}
    Thus the vector $(h_{i,j})_{i=1}^n$ converges strongly in $H^1(\R^n;\R^n)$. Passing to a subsequence, we have a.e.\ convergence of $\widetilde u_j$, the $h_{i,j}$ and all their first derivatives. By \cref{lem:trace}, each $h_i$ is a finite linear combination of eigenfunctions and hence smooth in $\Omega$. Put
    \begin{equation*}
        F=\frac{(h_1,\ldots,h_n)}{u_1},\qquad
        F_j=\frac{(h_{1,j},\ldots,h_{n,j})}{\widetilde u_j}
        =\mathbf P(\mathcal T_j).
    \end{equation*}
    Since $\int_\Omega |F|^2u_1^2\dd X=1/K_n\in(0,1)$ and $\Omega$ is connected, there is a ball $U\Subset\Omega$ on which $0<|F|<1$. On $U$ define $\mathcal T=\mathbf P^{-1}\circ F$. The chain rule and $u_1>0$ give
    \begin{equation*}
        (\mathcal T_j,D_X\mathcal T_j)\longrightarrow
        (\mathcal T,D_X\mathcal T)\qquad\text{a.e.\ in }U.
    \end{equation*}
    Passing pointwise to the limit in $\widetilde u_j^2=\rho(\mathcal T_j)\det D_X\mathcal T_j$ and using continuity gives
    \begin{equation}\label{eq:local-jacobian}
        u_1^2=\rho(\mathcal T)\det D_X\mathcal T\qquad\text{in }U.
    \end{equation}
    In particular $D_X\mathcal T$ is positive definite, since it is positive semidefinite by convergence and continuity.

    \medskip
    \noindent\textbf{Step 3. Identification of the ground state.}\quad
    Denote the expression in braces in \eqref{eq:nullfinal} by $\mathcal Q(z,D)$. Changing variables by $z=\mathcal T_j(X)$ and applying Fatou's lemma on $U$, we get
    \begin{equation*}
        \int_U \frac{u_1^2\tau(\mathcal T)}{|\mathcal T|^2}
        \mathcal Q(\mathcal T,D_X\mathcal T)\dd X
        \leq 4\liminf_j\left(\E(\widetilde u_j)-\sum_i\E(h_{i,j})\right)=0
    \end{equation*}
    by \eqref{eq:nodefect}. By continuity and \cref{lem:radial}, both squares vanish on $U$. Thus, at $z=\mathcal T(X)=s\theta$, with $\Pi=\theta\otimes\theta$ and $Q=\Id-\Pi$, we have $D_X\mathcal T=m(\Pi+xQ)$ for some $m>0$.
    The inverse radial map $Y_0(s\theta)=r(s)\theta$ satisfies $DY_0=(r/s)(x\Pi+Q)$ by \eqref{eq:chartchoice}. Hence
    \begin{equation*}
        D_X(Y_0\circ\mathcal T)=\kappa\Id,\qquad \kappa=rxm/s>0.
    \end{equation*}
    For each $i$, commuting the $i$ and $k$ derivatives of the $k^{\mathrm{th}}$ component with $k\ne i$ yields $\partial_i\kappa=0$. Thus $Y_0\circ\mathcal T(X)=\kappa X+b$ on $U$ for constants $\kappa>0$ and $b\in\R^n$. Since $\rho=(\zeta\circ Y_0)^2\det DY_0$ by \eqref{eq:chart}, \eqref{eq:local-jacobian} gives
    \begin{equation*}
        u_1(X)=\kappa^{n/2}\zeta(\kappa X+b)\qquad\text{on }U.
    \end{equation*}
    Applying $-\Delta$ gives $\kappa^2 A_n=A_n$, so $\kappa=1$. The power series for $J_{n/2-1}$ \cite[(10.2.2)]{DLMF} shows that $\zeta$ extends to a real analytic function of $|y|^2$ on all of $\R^n$, and $u_1$ is real analytic in $\Omega$ since $u_1(X)e^{\sqrt{A_n}\,a}$ is harmonic in $(X,a)$. Analytic continuation gives $u_1(X)=\zeta(X+b)$ throughout $\Omega$. As $\Omega$ is connected, meets $\B^n-b$ and cannot meet its boundary by positivity of $u_1$, we have $\Omega\subset\B^n-b$.

    \medskip
    \noindent\textbf{Step 4. Equality up to a set of zero capacity.}\quad
    As $\Omega\subset\B^n-b$ and $\lambda_1(\Omega)=A_n$, the observation
    after \eqref{eq:minmax} gives $\capH((\B^n-b)\setminus\Omega)=0$.
    Conversely, the same observation gives equality of all eigenvalues when
    $\Omega$ agrees with a ball up to a set of zero capacity. Undoing the
    normalization completes the proof.
\end{proof}

\section{The energy comparison for the transported trial functions}\label{sec:completion}
We subtract the derivatives of the model transport before completing the squares. Only two errors remain, one in the tangential block of $D$ and one in its mixed entries.

\subsection{The radial coefficients and the energy estimate}
Recall that $\mathcal R=r\partial_r$, $\dot f=s\partial_s f=x\mathcal R f$, $Y=g^2/(1-g^2)$, $x=1+\beta$, and $\mathcal A=\beta+\mathcal R x$. For $0<r<1$, set
\begin{equation}\label{eq:geom}
    \begin{aligned}
        e&=1-\frac{1}{x}, & \dot e&=\mathcal R\log x, & A_*&=x^2-1,\\
        D_0&=A_*-\dot e, & \Theta&=\frac{D_0}{x}, & \psi&=\frac{D_0}{A_*}.
    \end{aligned}
\end{equation}
For the trace terms we use the solution $\alpha$ of
\begin{equation}\label{eq:aode}
    \mathcal R\alpha=\left(\frac{1+4Y}{x}-1+2\dot e\right)\alpha-(e+\dot e)+2\psi
\end{equation}
which remains bounded as $r\uparrow1$. Its existence and uniqueness are established in \cref{sec:radial}. Write
\begin{equation*}
    \gamma=1-\alpha,\qquad y=1/x.
\end{equation*}
Set
\begin{equation}\label{eq:correction}
    \lambda_*=3\beta+e^2+\beta e\psi,\qquad
    \delta=\beta(1-y^2)+(x+y-1)\psi.
\end{equation}
Before completing squares, the coefficient of the mixed entries is
\begin{equation*}
    \Xi=S_r+S_t+\dot\lambda_*+(h_T-2)\lambda_*
       +(1+y^2+2\psi)\mathcal A+2e\psi-2\beta^2-4\beta\delta.
\end{equation*}
The following comparison will be proved in \cref{sec:radial}.

\begin{lemma}[Radial comparison]\label{lem:radial}
    The functions $\alpha$ and $\psi$ extend smoothly to $[0,1]$ and are even at $r=0$. Moreover, $\psi(0)=0$ and $0<\alpha\leq1/4$ on $[0,1]$. For $0<r<1$, the two functions
    \begin{equation}\label{eq:hatEs}
        E_{\mathrm{tan}}=\Theta-\frac{\psi^2}{\gamma},\qquad
        E_{\mathrm{mix}}=\Xi-\frac{n\delta^2}{1+N\alpha y^2}-\frac{2x\psi^2}{\gamma}
    \end{equation}
    satisfy $E_{\mathrm{tan}}>0$ and $E_{\mathrm{mix}}>0$.
\end{lemma}

At $z=s\theta\in\mathcal B\setminus\{0\}$, take an orthonormal basis $e_0,\ldots,e_N$ with $e_0=\theta$. Write
\begin{equation*}
    \Pi=\theta\otimes\theta,\qquad Q=\Id-\Pi,\qquad D=\begin{pmatrix}m&z_*^{\mathsf T}\\ z_*&G_*\end{pmatrix},\qquad t_*=\tr G_*.
\end{equation*}
Here $D=\nabla^2\varphi(X)$ as in \cref{prop:otidentity}. For symmetric matrices put $\langle V,W\rangle=\tr(VW)$, $|V|^2=\tr(V^2)$.

\begin{proposition}\label{prop:completion}
    Under the hypotheses of \cref{prop:otidentity},
    \begin{equation}\label{eq:nullfinal}
        4\left(\E(\widetilde u)-\sum_{i=1}^n\E(h_i)\right)
        \geq\int_{\mathcal B}\frac{T}{s^2}
        \left\{E_{\mathrm{tan}}|G_*-xm\Id|^2+E_{\mathrm{mix}}|z_*|^2\right\}\dd z.
    \end{equation}
\end{proposition}

By \cref{lem:radial}, the integrand vanishes precisely when $D=m(\Pi+xQ)$. This is the form of the derivative of the map $r\theta\mapsto s(r)\theta$ on the ball, for which $m=s/(rx)$.

\subsection{Subtracting the model derivatives}
Use fixed axes agreeing with the chosen basis at the point of evaluation. Indices $k,l$ range from $0$ to $N$, and $i>0$ denotes a tangential index. Put
\begin{equation*}
    U=-sH,\qquad U_k=(U_{ijk})_{ij},\qquad
    V_k=D^{-1/2}U_kD^{-1/2},\qquad \sigma_k=\tr V_k.
\end{equation*}
Thus $s\partial_{c_k}D=-U_k$ and
\begin{equation}\label{eq:energy-V}
    sD_zc_k=-U_kD^{-1},\qquad s\Div c_k=-\sigma_k,\qquad
    s^2\mathcal K_D(H)=\sum_k |V_k|^2.
\end{equation}

Use the inverse radial map $Y_0(s\theta)=r(s)\theta$ from \cref{sec:rigidity}. Its derivative is
\begin{equation*}
    A_0=D_zY_0=\frac{\Pi+x^{-1}Q}{m_0},\qquad
    m_0=\frac{s}{rx},\qquad \dot m_0=-\mathcal A m_0.
\end{equation*}
The gradients in $X$ of the components of $Y_0\circ\nabla\varphi$, expressed in $z$, are $a_k=DA_0e_k$. For the model transport they are constant. To measure the deviation, put $p_0=1$, $p_i=x^{-1}$ and define
\begin{equation*}
    \mathcal D_k=\frac{sm_0}{p_k}D^{1/2}(\partial_k A_0)D^{1/2},
    \qquad B_k=V_k-\mathcal D_k.
\end{equation*}
Since $A_0$ is the Hessian of $\int_0^s r(v)\dd v$, $D_za_k=\sum_l(A_0)_{lk}D_zc_l+D(\partial_k A_0)$. Hence at the chosen point
\begin{equation}\label{eq:model-gradient}
    sm_0D^{-1/2}(D_za_k)D^{1/2}=-p_k B_k.
\end{equation}
In particular, $B_k$ vanishes for the model. Differentiating $A_0$ gives
\begin{equation*}
    \mathcal D_0=D^{1/2}(\mathcal A\Pi+eQ)D^{1/2},\qquad
    \mathcal D_i=\beta D^{1/2}(\theta\otimes e_i+e_i\otimes\theta)D^{1/2}.
\end{equation*}

Set $\omega=\mathcal A-2x\psi$. Taking $J(a):=J_1(a)$ for the unit weight in \eqref{eq:weighted-flux}, define
\begin{equation}\label{eq:twodiv}
    F_1=\frac{T}{s}\bigl\{\mathcal A mD\theta+\lambda_* DQD\theta\bigr\},
    \qquad F_2=T\alpha m_0^2\sum_k J(a_k).
\end{equation}
The sum in $F_2$ is invariant under orthogonal changes of the fixed axes. Write
\begin{equation*}
    R=xm\Id-D^{1/2}(x\Pi+Q)D^{1/2},\qquad
    q_b(V)=(1-b)|V|^2+b(\tr V)^2.
\end{equation*}
\begin{lemma}\label{lem:density-decomposition}
    With this notation,
    \begin{equation}\label{eq:corrected-density}
        \begin{aligned}
            \mathcal P&:=s^2\{\mathcal K_D(H)+\tr(SD^2)\}+\frac{s^2}{T}\Div(F_1+F_2)\\
            &=q_\alpha(B_0)-2\psi\langle B_0,R\rangle
              +\sum_{i>0}\{q_{\alpha y^2}(B_i)-2\delta(z_*)_i\tr B_i\}\\
            &\quad+\Theta|G_*-xm\Id|^2+\Xi |z_*|^2.
        \end{aligned}
    \end{equation}
\end{lemma}

\begin{proof}
    By \eqref{eq:aode} and \eqref{eq:sr},
    $\dot\alpha+(h_T-2\mathcal A)\alpha=-\omega$. Applying \eqref{eq:weighted-flux} with unit weight to $a_k$ and using \eqref{eq:model-gradient} gives
    \begin{equation*}
        \frac{s^2}{T}\Div F_2
        =\sum_k\bigl(q_{\alpha p_k^2}(B_k)-|B_k|^2\bigr)-\omega W,
        \qquad W=sm_0^2\sum_k\theta\cdot J(a_k).
    \end{equation*}
    This accounts for all terms involving $\alpha$. Put $U_T=\sum_{i>0}U_{0ii}$ and $L_z=\sum_{i>0}(z_*)_i\sigma_i$. By \eqref{eq:model-gradient},
    \begin{equation*}
        \begin{aligned}
            W&=\sum_k p_k^2\bigl\{(D^{1/2}B_kD^{1/2})_{0k}-D_{0k}\tr B_k\bigr\}\\
            &=U_{000}-m\sigma_0+x^{-2}(U_T-L_z)+e^2(mt_*-|z_*|^2),
        \end{aligned}
    \end{equation*}
    since the two contributions from $-\mathcal D_k$ have coefficients $e$ and $-x^{-2}\beta$.

    The terms in $(s^2/T)\Div F_1$ obtained by differentiating $D$ are
    $-\mathcal A(U_{000}+m\sigma_0)-\lambda_*(U_T+L_z)$ by \eqref{eq:energy-V}. Adding the linear part of $-\omega W$ gives
    \begin{equation*}
        -2\sum_k\langle V_k,\mathcal D_k\rangle
        -2\psi\langle V_0,R\rangle-2\delta L_z.
    \end{equation*}
    Indeed, $\sum_k\langle V_k,\mathcal D_k\rangle=\mathcal A U_{000}+(e+2\beta)U_T$ by symmetry of $U$, and \eqref{eq:correction} gives
    \begin{equation*}
        \lambda_*+\omega/x^2=2(e+2\beta-\psi),\qquad
        \lambda_*-\omega/x^2=2\delta.
    \end{equation*}

    It remains to replace $V_k$ by $B_k$ in the squares and linear pairings. The constant terms to subtract follow by block multiplication,
    \begin{equation*}
        \begin{aligned}
            \sum_k|\mathcal D_k|^2&=\mathcal A^2m^2+e^2|G_*|^2+2\beta^2mt_*+2(e\mathcal A+\beta^2)|z_*|^2,\\
            \langle\mathcal D_0,R\rangle&=e(xmt_*-|G_*|^2)-(\mathcal A+\beta)|z_*|^2,\qquad
            \tr\mathcal D_i=2\beta(z_*)_i .
        \end{aligned}
    \end{equation*}
    Holding $D$ fixed, $s\nabla m=2QD\theta$, $s\Div(D\theta)=t_*$ and $s\Div(DQD\theta)=|G_*|^2-mt_*-|z_*|^2$. Hence the remaining coefficients of $m^2$, $|G_*|^2$ and $mt_*$ are, by \eqref{eq:sr} and \eqref{eq:correction},
    \begin{equation*}
        \begin{aligned}
           S_r+\dot{\mathcal A}+(h_T-1)\mathcal A-\mathcal A^2&=Nx^2\Theta,\\
           S_t+\lambda_*-e^2+2e\psi&=\Theta,\\
           \mathcal A-\lambda_*-\omega e^2-2\beta^2-2\beta\psi&=-2x\Theta.
        \end{aligned}
    \end{equation*}
    They give $\Theta|G_*-xm\Id|^2$. The coefficient of $|z_*|^2$ is
    \begin{equation*}
        S_r+S_t+\dot\lambda_*+(h_T-2)\lambda_*+2\mathcal A+\omega e^2
        -2(e\mathcal A+\beta^2)+2\psi(\mathcal A+\beta)-4\beta\delta
    \end{equation*}
    which equals $\Xi$ since $2-2e+e^2=1+y^2$ and $\beta-xe^2=e$.
\end{proof}

\subsection{Completion of the squares and integration}
\begin{proof}[Proof of \cref{prop:completion}]
    Put $C_0=B_0-\psi R/\gamma$ and $C_i=B_i-\delta(z_*)_i\Id/(1+N\alpha y^2)$ for $i>0$.
    Since $|R|^2=|G_*-xm\Id|^2+2x|z_*|^2$ by cyclicity of the trace, \eqref{eq:corrected-density} gives
    \begin{align*}
        \mathcal P={}&E_{\mathrm{tan}}|G_*-xm\Id|^2+E_{\mathrm{mix}}|z_*|^2\\
        &+\gamma|C_0|^2+\alpha(\tr B_0)^2+\sum_{i>0}q_{\alpha y^2}(C_i).
    \end{align*}
    Thus $\mathcal P\geq\tfrac34\sum_k|C_k|^2$ by \cref{lem:radial}.

    By \eqref{eq:otidentity}, $T\mathcal P/s^2=T\mathcal L+\Div F$ with
    $F=F_1+F_2-F_0$. We claim that
    \begin{equation*}
        |F|/T\leq C\left(\sqrt{\mathcal P}/s+\sum_k|L_k|+1+d_0^{-1}\right).
    \end{equation*}
    Indeed, by \eqref{eq:energy-V}, \eqref{eq:model-gradient} and $m_0a_k=p_k c_k$ at the chosen point,
    \begin{equation*}
        s(D_zc_k)c_k=-D^{1/2}V_kD^{1/2}e_k,\qquad
        sm_0^2(D_za_k)a_k=-p_k^2D^{1/2}B_kD^{1/2}e_k.
    \end{equation*}
    Since $D$ is bounded, we obtain
    \begin{equation*}
        |J_T(c_k)|\leq C(|L_k|+|V_k|/s),\qquad
        m_0^2|J_1(a_k)|\leq C|B_k|/s.
    \end{equation*}
    The quantities $\mathcal A,\beta,e,\lambda_*,\delta,\psi x$ are $O(s^2)$ at zero and
    $O(d_0^{-1})$ at the boundary. Thus $|V_k-C_k|+|B_k-C_k|+s|F_1|/T\leq Cs(1+d_0^{-1})$,
    proving the claim.

    Take a smooth cutoff $0\leq\chi\leq1$ vanishing for $d_0\leq\eps$ and equal to one
    for $d_0\geq2\eps$, with $|\nabla\chi|\leq C/\eps$.
    Then $\int T|\nabla\chi|^2\dd z=O(\eps^{1/2})$ by \eqref{eq:densities}.
    At zero $V_k=O(s)$, so $\mathcal P=O(s^2)$ by \eqref{eq:corrected-density}. Also $F_1=O(s)$ and $F_0,F_2$ are smooth there. Integration by parts and Cauchy--Schwarz give
    \begin{equation*}
        I_\chi:=\int_{\mathcal B}\chi^2 T\mathcal P/s^2\dd z
        =\int_{\mathcal B}\chi^2T\mathcal L\dd z+o(1)(1+\sqrt{I_\chi}).
    \end{equation*}
    Hence $I_\chi$ stays bounded. Fatou's lemma gives $T\mathcal P/s^2\in L^1(\mathcal B)$,
    and dominated convergence gives $\int_{\mathcal B}T\mathcal P/s^2\dd z=\int_{\mathcal B}T\mathcal L\dd z$.
    Dropping the final three nonnegative terms in $\mathcal P$ and using \eqref{eq:before-integration} proves \eqref{eq:nullfinal}.
\end{proof}

\section{Proof of the radial comparison}\label{sec:radial}
In this section we prove \cref{lem:radial} for every $n\geq2$.
We first compare the logarithmic derivatives of $g$ and $s$ and estimate the trace weight $\alpha$.
This gives $E_{\mathrm{tan}}>0$. For the mixed term, we eliminate the derivatives by the radial equations.
The estimate $\mathcal R x>2\beta+4(xP-1)Y$ will serve twice.
It bounds the derivative used in the trace estimate and removes $W$ from the angular error.
A linear differential inequality then controls the term containing the dimension.
Two applications of Cauchy--Schwarz leave a positive coefficient of $(W-a-b)^2$,
so we can finish by using its lower bound and $u+h=1$.

\subsection{The angular quotient and the radial comparison}\label{sec:order}
Throughout this section we use $t=r^2$ and $v=1-t$. Unless otherwise indicated, primes on functions of $t$ denote differentiation with respect to $t$. We retain $P,w,U$ from \cref{lem:profiles}. Our first objective is to show that
\begin{equation*}
    \mathcal R\log g=P>1/x=\mathcal R\log s.
\end{equation*}
To this end, put
\begin{equation*}
    K=\frac{(\partial_r g)^2}{1-g^2},\qquad
    f=(n-2)\frac{1-P^2}{t}+w-4P'.
\end{equation*}
In \eqref{eq:stressP} we will see that the derivative of a positive multiple of $xP-1$ has the sign of $d-f-2K$, with the weighted difference vanishing at both endpoints. It is thus enough to prove that $f$ and $K$ are increasing. We first establish the convexity of $P^2$, which enters both comparisons.

\subsection{Convexity of the square of the logarithmic derivative}\label{sec:concavity}
We compare $P^2$ with its tangent lines.

\begin{lemma}\label{lem:pshape}
    For $P(t)=\mathcal R\log g$, we have
    \begin{equation*}
        (P^2)''>0,\qquad
        S(t):=(1-P^2)/t\ \text{satisfies}\ S'(t)<0
        \qquad(0<t<1).
    \end{equation*}
    In particular,
    \begin{equation*}
        2w(0)=S(0)>1=S(1),\qquad
        1-t<P<\sqrt{1-t},\qquad
        \frac 12<-\frac{(1-t)P'}{P}<1.
    \end{equation*}
\end{lemma}
\begin{proof}
    Let $m=n-2$ and $M=m+2\mathcal R\log\zeta$. Recall that $\mathcal R=2t\partial_t$.
    The radial equations give
    \begin{equation}\label{eq:radialpair}
        2\mathcal R M=m^2-4A_n t-M^2,\qquad
        \mathcal R P=N-dt-MP-P^2 .
    \end{equation}
    At $t_*\in(0,1)$ let $b-ct$ be the tangent to $P^2$. Then
    $c=-(P^2)'(t_*)>0$ and $b=P(t_*)^2+ct_*=1+t_*^2S'(t_*)>0$.
    On $[0,t_*]$ define
    \[
        P_*=\sqrt{b-ct},\qquad
        M_*=\frac{N-dt}{P_*}-P_*-\mathcal R\log P_*,\qquad
        \Phi=2\mathcal R M_*+M_*^2-m^2+4A_n t .
    \]
    The second equation holds for $P_*,M_*$. The residual $\Phi$ in the first is strictly convex.
    Indeed, put $u=ct/P_*^2=-\mathcal R\log P_*$ and $k=(bd/c-N)/P_*$.
    Then $M_*=(d/c-1)P_*-k+u$. Since $\mathcal Rk=uk$ and
    $\mathcal Ru=2u(1+u)$, the terms involving $d/c-1$ in $\Phi$ are affine.
    Up to an affine function, $\Phi=(k-2u)^2+u(u+4)$.
    Using $P_*^2 k'/c=k/2$ and $P_*^2u'/c=1+u$ gives
    \[
        \frac{8P_*^4}{c^2}\Phi''=(4k-12-15u)^2+3u(8+5u)>0 .
    \]
    By tangency, $\delta_P=P_*-P$ and $\delta_M=M_*-M$ vanish at $t_*$.
    They satisfy
    \begin{equation}\label{eq:twoode}
        \mathcal R\delta_P+(M+P_*+P)\delta_P=-P_*\delta_M,\qquad
        \mathcal R\delta_M+\tfrac12(M_*+M)\delta_M=\tfrac12\Phi .
    \end{equation}
    Suppose $b\le1$. Then $M_*(0)=N/\sqrt b-\sqrt b\ge m=M(0)$.
    The integrating factors in $\log r$ vanish at zero since both coefficients are
    positive there, except in the second equation when $m=0$ and $b=1$.
    In this case the coefficient is $O(t)$, so the factor stays bounded and $\delta_M(0)=0$.
    Thus both weighted differences vanish at both endpoints.
    By Rolle's theorem $\delta_M$ has an interior zero, and $\Phi$ has
    a zero on either side of it. Strict convexity gives $\Phi(0)>0$ and $\Phi(t_*)>0$.

    This excludes $b=1$, which would give $\Phi(0)=0$.
    Since $b$ varies continuously with $t_*$ and tends to zero at one,
    $b<1$ everywhere. Thus $S'<0$ and the preceding argument applies at
    every $t_*$. At contact, \eqref{eq:twoode} gives
    \[
       4t_*^2(P^2)''(t_*)=-2P_*(t_*)\mathcal R^2\delta_P(t_*)
        =P_*^2(t_*)\Phi(t_*)>0 .
    \]
    The bounds on $S$ and $P$ follow from $S(0)=2w(0)$, $S(1)=1$ and
    $w<1$ in the interior. Evaluating the tangent lines of the strictly
    convex $P^2$ and the strictly concave $P$ at one gives the logarithmic
    derivative bounds.
\end{proof}

We shall use the notation
\begin{equation}\label{eq:secant}
    S=(1+P)w,\qquad
    L=-P'=w+tw',\qquad q=-S'=w^2-2P w'.
\end{equation}
We have $q>0$ and $L^2-P L'>0$ in the interior by \cref{lem:pshape}. The pole expansion gives $w,w',w''>0$.

\subsection{A common comparison for the two derivatives}\label{sec:increasing}
\begin{proposition}\label{prop:increasing}
    For $H_*=Pw+2L$ and $f=(N-1)S+w+4L$ we have
    \begin{equation*}
        2H_*'>Nq,\qquad f'>3(q+w')\qquad(0\leq t<1).
    \end{equation*}
    In particular, $H_*$ and $f$ have strictly positive derivatives on $[0,1]$.
\end{proposition}
\begin{proof}
    Write $H=H_*$ and put $V=2U-Nw$, $Y_*=PV$ and $D=Y_*-H$.
    The radial equations $2tU'=tU^2-nU+A_n$ and
    $2tw'=d-2UP-(n+2)w+tw^2$ give
    \begin{equation}\label{eq:riccatiV}
        2tV'=\tfrac12tV^2-V+Q,\qquad
        Q=\tfrac12N(N+2)S+2A_n-Nd,\qquad Y_*=d-H-NS .
    \end{equation}
    Thus $d-f=D+3Pw$ and $h:=-D'=2H'-Nq=f'-3(q+w')$.
    As $t\uparrow1$, $V=4/(1-t)+O(1)$ and $P\sim L(1)(1-t)$, so
    $D(1)=H(1)=2L(1)$ and $\Delta_n=6L(1)$.
    Also $V\geq0$ on $[0,1)$. Indeed a component of $\{V<0\}$ with endpoints
    $s<u$ would give $Q(s)\leq0\leq Q(u)$, even for $s=0$ since $Q(0)=V(0)$.
    This contradicts the strict decrease of $S$.

    Substitute $V=Y_*/P$ and $2Y_*'=Nq-h$ in \eqref{eq:riccatiV}. Since $2L=H-Pw$,
    \begin{equation*}
        \frac{t}{P}h=\frac{t}{2P^2}(H^2-D^2)+\frac{Ntq}{P}+Y_*-Q.
    \end{equation*}
    Set $A=w^2+w'$, $Z=2L-w=w+2tw'$ and $B=P+2tL=1+tZ$.
    Since $H=Z+S$ and $tq/P=w/P-Z$, we have
    \[
       2Z'=h+(N+2)q,\qquad (tq/P)'=A/P^2-Z'.
    \]
    Differentiate the equation for $th/P$ and multiply by $2P^2$.
    Using $(t/P^2)'=B/P^3$ and $tH=B-P^2$ gives
    \begin{equation}\label{eq:Hcompare}
       \begin{aligned}
          2tPh'+\{P+(N+2)P^2-2tD\}h&=\frac BP R,\qquad R=H^2-D^2+NJ,\\
          J&=Pq+\frac{2P}B A>0 .
       \end{aligned}
    \end{equation}
    To compare $J'$ with $-Hq$, put $T=(3-2P)/B$. Then
    $t^2q=1-PB$ and $2t^2A/B=1-PT$, so $t^2J=P\{2-P(B+T)\}$.
    Since $2tP'=P-B$, $t(BT)'=B-P$ and $tB'=B-1+t^2Z'$, we obtain
    \begin{align*}
       \frac{t^3B}{P^2}(J'+Hq)
       &=B\{(1+P)B+T-3-t(B+T)'\}\\
       &=-(B-1)^2(T-P)-t^2Z'(B-T)<0 .
    \end{align*}
    Indeed $B(T-P)=2tw+t^2q$ and $B(B-T)=t^2(Z^2+4w')$.
    Dividing by $t^3$ gives $J'+Hq=-2w^3<0$ at zero.
    If $h\le0$ and $R=0$ in $[0,1)$, then $D>H$ since $D+H=PV\ge0$.
    Hence $R'=(H+2D)h+N(J'+Hq)<0$.

    Using $D=P(2U-Nw)-H$, we can write \eqref{eq:Hcompare} as
    \[
        (Ih)'=\frac{IB}{2tP^2}R,\qquad
        I=\frac{t^{(N+3)/2}\zeta^4}{G(v)^N P^2}.
    \]
    Indeed $(\log I)'=(N+3)/(2t)-2U+Nw/2+2L/P$. Since $\zeta$ and $P$ vanish simply at one, $Ih$ vanishes at both endpoints.
    A nonpositive interior minimum would give $R=0$ and $R'\ge0$, a contradiction.
    Thus $h>0$ in the interior. If $h(0)=0$, then $R(0)=(N+3)h(0)=0$ and $R'(0)<0$,
    so $Ih$ would decrease from zero. The assertions at one follow by continuity
    and $q(1)=1$.
\end{proof}

\subsection{Estimates for the derivatives of the angular quotient}\label{sec:logcomparison}
\begin{lemma}\label{lem:Hstar}
    For $0\leq t<1$,
    \begin{equation}\label{eq:Kchain}
        0<K-H_*<L,\quad K'>0,\quad (PK)'<0,\quad wK>\sqrt3\,(w^2+w') .
    \end{equation}
\end{lemma}
\begin{proof}
    Set $\tau=1-g^2$. Since $-\tau'=G(v)^2P$ and
    $\tau K=-P\tau'=G(v)^2P^2$, differentiation gives
    \begin{equation*}
       (\tau K)'=\tau'H_*,\qquad
       (\tau PK)'=\tau'P(H_*+L).
    \end{equation*}
    Both products vanish at one. Hence $K$ and $PK$ are the averages
    of $H_*$ and $P(H_*+L)$ on $[t,1]$ with weight $-\tau'$.
    By \cref{prop:increasing}, $H_*$ is strictly increasing, whereas
    \begin{equation*}
       [P(H_*+L)]'=P(Pw)'-LPw-3(L^2-PL')<0
    \end{equation*}
    by $(Pw)'=-q-w'$ and \cref{lem:pshape}. Thus $H_*<K<H_*+L$
    for $0\le t<1$ and $K(1)=H_*(1)$ by continuity of the first average.
    Also $PK'=K(K-H_*)$ gives $0<K'/K<L/P$.

    For the last estimate put $A=w^2+w'$. Since $w^2-2Pw'=q\ge0$,
    $w^2/A\ge2P/(1+2P)$. Hence
    \[
       \frac{wK}A>\frac{wH_*}A=2(1-P)+\frac{3Pw^2}A
       \ge\frac12\left(1+2P+\frac3{1+2P}\right)\ge\sqrt3 .\qedhere
    \]
\end{proof}
\subsection{The radial coordinate and the stress equations}\label{sec:stress}
Put $g_*=d-f$ and recall that $K=P^2/F$ and, by \eqref{eq:geom}, $D_0=x^2-1-\mathcal R\log x$. Put $K_0=N+H_0$. Two consequences of the stress identities are
\begin{equation}\label{eq:xsystem}
    \mathcal R x=(2-K_0)x+N-2-4Y,\qquad
    \mathcal R K_0=K_0-Nx-4P^2Y(1+Y).
\end{equation}
The first follows from \eqref{eq:beta-transport} and $x=1+\beta$. The second follows by substituting \eqref{eq:chartchoice} into the formula for $R_r$ in \eqref{eq:radial-stress}. These give the first-order identity
\begin{equation}\label{eq:D0}
    \begin{aligned}
        \mathcal R D_0+
        \left(2x^2-1+\frac{N-2-4Y}{x}\right)D_0
        &=
        \frac{(x^3-1-2Y)^2+(x^2-1)^3}{x^2} \\
        &\quad-\frac{4Y(1+Y)}{x^2}(xP-1)^2.
    \end{aligned}
\end{equation}
Indeed, differentiate $D_0=x^2-3+K_0+(4Y+2-N)/x$, use $\mathcal R Y=2PY(1+Y)$
and complete the square in $P$. Since $x=1+B_1r^2+O(r^4)$, both $x^2-1$
and $\mathcal R\log x$ have leading expansion $2B_1r^2+O(r^4)$, so $D_0=O(r^4)$.
The integrating factor of \eqref{eq:D0} is comparable to $r^{N-1}$ at zero.

\begin{lemma}\label{thm:Dpositive}
    For the coordinate in \eqref{eq:chartchoice} we have $xP>1$ and $D_0>0$
    for $0<r<1$. Moreover,
    \begin{equation}\label{eq:amgmstress}
        4Y(1+Y)(xP-1)^2<\tfrac{16}{81}(x^2-1)^3.
    \end{equation}
\end{lemma}
\begin{lemma}\label{lem:upperproduct}
    For $0<t<1$ we have
    \[
       0<\eps=xP-1<(1-P)/\sqrt6.
    \]
\end{lemma}
\begin{proof}[Proof of \cref{thm:Dpositive,lem:upperproduct}]
    Set $\eps=xP-1$ and $I=r^{n-3}T_0/P$. Recall from \cref{prop:increasing}
    that $Y_*=P(2U-Nw)=d-H_*-NS$, $A=w^2+w'$ and $B=P+2tL$.
    As $L-Pw=tA$, we have
    \[
       g_*=Y_*-2tA,\qquad K_0=N-2tU-2PY=NP-\frac tP Y_*-2PY .
    \]
    Since $I(1+\eps)=r^{n-3}T_0x$, the first equation of \eqref{eq:xsystem} gives
    \[
       \frac{2P}I[I(1+\eps)]'=\frac{P^2}t\{\mathcal R x+(K_0-2)x\}
       =(N-2)\frac{P^2}t-4K .
    \]
    Hence $2PI'/I=P(K_0-2-\mathcal R\log P)/t$ yields
    \begin{equation}\label{eq:stressP}
        \frac{2P I'}{I}=(N-2)\frac{P^2}{t}-g_*-2K,\qquad
        \frac{2P(I\eps)'}{I}=g_*-2K .
    \end{equation}
    The product $I\eps$ vanishes at zero since $\eps=O(r^2)$, and at one
    since $T_0/P=O((1-r)^3)$ and $xP$ has a finite limit.
    By \cref{prop:increasing} and \eqref{eq:Kchain}, $g_*-2K$ is strictly decreasing.
    Thus $(I\eps)'$ changes sign once, from positive to negative, and $\eps>0$.

    For the upper bound, put $C=Y_*-2K$.
    Since $\mathcal R Y=2PY(1+Y)$, the second equation of \eqref{eq:xsystem}
    cancels the term in $\mathcal R Y$. Thus
    \[
       Nx=(1-\mathcal R)(NP-tY_*/P)-2BY
          =NB+\frac{tB}{P^2}C+\frac{2t^2}P Y_*' .
    \]
    Multiplying by $P$ and using $PB=1-t^2q<1$ and
    $2Y_*'=Nq-h$ with $h>0$ from \cref{prop:increasing} gives
    \[
       N\eps=\frac{tB}P C-t^2h,\qquad C>\frac{NP^2}t\eps>0 .
    \]

    Write $\delta=1-P$ and $J=I/g^N$. As $2t(\log g)'=P$, \eqref{eq:stressP} gives
    \[
       \frac{2P}J(J\eps)'=C-\frac{NP^2}t\eps-2tA>-2tA,\qquad
       -\frac{2P}J(J\delta)'=\delta(C+4K)-2tA .
    \]
    Since $\delta=tw$, \eqref{eq:Kchain} gives
    $\delta(C+4K)-2tA>2tA(2\sqrt3-1)>2\sqrt6\,tA$.
    Thus $\mbox{$[J(\sqrt6\,\eps-\delta)]'>0$}$. This product tends to zero at one,
    so $\sqrt6\,\eps<\delta$.

    To bound the last term of \eqref{eq:D0}, measure $\eps$ as a fraction of
    $P\beta=\delta+\eps$. The preceding estimate gives
    \[
       z=\frac{\eps}{\delta+\eps}<\frac13,\qquad
       P^2(x^2-1)=\frac{\delta}{(1-z)^2}\{1+(1-2z)P\}.
    \]
    By $tK<t(H_*+L)=P\delta+3tL$ and $2tPL<1-P^2$,
    $2P^3(1+Y)=2P(P^2+tK)<3-P^2$. Thus
    \begin{align*}
       \frac{4P^6Y(1+Y)}{9\delta}
       &<(1-P^2/3)(1+P+2P^2/3)\\
       &<1+P+P^2/3<\{1+(1-2z)P\}^3 .
    \end{align*}
    Since $\eps=\delta z/(1-z)$, we get
    \[
       \frac{4Y(1+Y)\eps^2}{(x^2-1)^3}
         <\{3z(1-z)^2\}^2\le(4/9)^2
    \]
    by AM--GM applied to $z,(1-z)/2,(1-z)/2$.
    The right side of \eqref{eq:D0} is positive, so integration from zero gives $D_0>0$.

\end{proof}
\subsection{Bounds for the radial derivative of \texorpdfstring{$x$}{x}}
Keep $\eps=xP-1$. Write $y=1/x$, $A_*=x^2-1$, $\sigma=x/(x+1)$, $b=1-\sigma=1/(x+1)$, $\nu=2\sigma-1$ and
\begin{equation}\label{eq:normalized}
    \partial=\frac{x}{2Y}\mathcal R,\quad k=\frac{\mathcal R x}{2Y},\quad
    p=\frac{A_*}{2Y},\quad \beta_1=\frac{\beta}{2Y},\quad
    G_1=k+\beta_1,\quad \gamma_1=\eps(1+1/Y).
\end{equation}
Thus $c=xp-k=xD_0/(2Y)>0$ by \cref{thm:Dpositive}. We shall prove
$3p/2<G_1<2/3$ using a single equation. From \eqref{eq:xsystem},
\begin{equation}\label{eq:firstnorm}
    \begin{aligned}
        \partial y&=-ky,\qquad \partial\eps=(1+\eps)k-(1+\eps)^2L/K,\\
        \partial\log p&=(2+2/A_*)k-(1+\eps)(1+1/Y),\\
        \partial G_1&=G_1^2+G_1-1+\gamma_1(\eps-G_1)+\frac{2G_1-3p+Nc}{2Y} .
    \end{aligned}
\end{equation}
For the last equation, differentiate $2YG_1=(3-K_0)x+N-3-4Y$, eliminate
$K_0$ by the same identity and use $\mathcal R Y=2PY(1+Y)$.

\begin{proposition}\label{prop:threehalf}
    We have $k>(1/2+\sigma)p$, or equivalently $\mathcal R x>\beta(2+3\beta/2)$.
\end{proposition}
\begin{proof}
    Write $a=1/2+\sigma$, $W=1/p$ and $\delta=1-P$.
    Put $C=Y_*-2K$ as in \cref{lem:upperproduct}. Substitute
    $K_0=NP-tC/P-4PY$ in \eqref{eq:xsystem} and use $tC>NP^2\eps$ to get
    \begin{equation}\label{eq:Wzero}
        \mathcal R x=2\beta+4\eps Y+(1+\eps)tC/P^2-N\eps>2\beta+4\eps Y .
    \end{equation}
    Thus $\sigma$ increases. For $F_1=G_1-3p/2=k-ap$, \eqref{eq:firstnorm} gives
    \begin{equation}\label{eq:Jone}
       \begin{aligned}
          \partial(IF_1)&=I\mathcal J_1,\qquad
          \partial\log I=\gamma_1-1-F_1+(N+1)/(2Y),\\
          \mathcal J_1+1&=(p+\eps\gamma_1)+p(2-9p/4)+\tfrac{N+3}2(1-\sigma^2)p^2 .
       \end{aligned}
    \end{equation}
    We show that all three summands have negative derivative wherever $F_1\le0$.

    At such a point, $4\eps Y<3\beta^2/2$ by \eqref{eq:Wzero}.
    Since $tL>\delta$, \eqref{eq:Kchain} gives $tK>tH_*>\delta(2+P)$.
    With $z=\eps/(P\beta)=\eps/(\delta+\eps)<1/3$, this yields
    \[
       16z(1-z)<8\eps tK/(P\beta)^2<3,\qquad z<1/4 .
    \]
    As $\nu=(\delta+\eps)/(1+\eps+P)$, we obtain
    \[
       W>\frac{2(1-z)(2+P)}{1+\eps+P}
         =(1-z)\{3+(1-4z)\nu\}>3(1-z)>9/4 .
    \]
    By $k\le ap$, $(2a-2)/A_*=b^2$ and $\delta=(1+\eps)(1-z)(1-y)$,
    \begin{align*}
       \partial\log p&\le(2+\sigma^2)p-1-\gamma_1,\\
       \frac{\partial\eps}p&<(1+\eps)a-\frac{2\delta}{1-y^2}
        =(1+\eps)\{\tfrac12-(1-2z)\sigma\}<(1+\eps)b/2 .
    \end{align*}
    Since $Y$ increases, $\partial(\eps\gamma_1)<2\gamma_1\partial\eps$.
    Using $(1+\eps)b<1$ and $\gamma_1>\eps$, we find that both
    $\partial p/p^2$ and $\partial(p+\eps\gamma_1)/p^2$ are bounded above by
    \[
       2+\sigma^2-W\{1+[1-(1+\eps)b]\gamma_1\}<2+\sigma^2-W(1+\eps)(1-b\eps).
    \]
    This is negative. Indeed $(1+\eps)(1-z)=1-\eps/\beta$ and
    $z<1/4$ gives $\eps<\nu/(2\sigma+1)$. Thus
    \[
       W(1+\eps)(1-b\eps)>3(1-\eps/\beta)(1-b\eps)
       >2+\sigma^2+\frac{2\nu b^3}{(2\sigma+1)^2},
    \]
    where the last expression is the value at $\eps=\nu/(2\sigma+1)$.
    Hence $\partial\mathcal J_1<0$ since $p<4/9$.

    The positive integrating factor $I$ is comparable to $r^{N+1}$ at zero,
    so $IF_1$ vanishes there. At one, $k/p\to\Delta_n/4=3L(1)/2>3/2$.
    A nonpositive interior minimum of $IF_1$ would require $\mathcal J_1=0$
    and $\partial\mathcal J_1\ge0$, a contradiction.
\end{proof}

\subsection{The trace weight and the tangential coefficient}\label{sec:transportfactor}
By \cref{prop:threehalf}, we may use $x$ as the independent variable. With $\psi$ as in \eqref{eq:geom}, set
\begin{equation}\label{eq:lastvars}
    \begin{aligned}
        &e=1-y,\quad W=1/p,\quad u=\psi/e,\quad
        h=1-u,\quad a=1+\beta h=kW,\\
        &\mathcal Z=W-a-b,\qquad \Gamma=\eps(W+2/A_*).
    \end{aligned}
\end{equation}
In particular $\beta b=\nu$, $A_*b=\beta$, $\beta_1=b/W$.
The identity $a=kW$ follows from $D_0=x^2-1-\mathcal R\log x$.
\Cref{thm:Dpositive} and \cref{prop:threehalf} give $u>0$ and $h>b/2$.

\begin{lemma}\label{lem:sharpsum}
    With $G_1=k+\beta_1$ we have, throughout the open interval,
    \begin{equation*}
       \partial G_1>\tfrac14(3G_1-2)(G_1+2),\qquad
       G_1<\tfrac23,\qquad \tfrac94<\tfrac32(a+b)<W<1+3x .
    \end{equation*}
\end{lemma}
\begin{proof}
    The key observation from \eqref{eq:Wzero} is
    \[
       G_1-3\beta_1=k-2\beta_1>2\eps,\qquad
       2G_1-3p+Nc\ge G_1-3\beta_1+\beta\nu p>2\eps+\beta\nu p ,
    \]
    since $c=(x+b)p-G_1>0$ and $x+4b-3=\beta\nu$.
    Hence by \eqref{eq:firstnorm}, wherever $G_1\le1$,
    \[
       \partial G_1-\tfrac14(3G_1-2)(G_1+2)>
       (\eps-G_1/2)^2+\frac{2\eps(1+\eps-G_1)+\beta\nu p}{2Y}>0 .
    \]
    At one $a\to\Delta_n/4$, $xP\to4/3$ and $P^2Y\to\Delta_n/3$,
    so $W\to3\Delta_n/8$ and $G_1=(a+b)/W\to2/3$.
    Since $\partial G_1>0$ on $2/3\le G_1\le1$, no value in this interval
    can be followed by the limit $2/3$. Thus $G_1<2/3$ everywhere,
    proving the differential inequality and the lower bound on $W$.
    Finally $2P^3(1+Y)<3-P^2$ from the proof of \cref{thm:Dpositive} gives
    $2Y<(P^{-2}-1)\{3/P+2P/(1+P)\}$. As $x>1/P$, we obtain $W<1+3x$.
\end{proof}
\begin{lemma}\label{lem:angular-barrier}
    For $0<r<1$,
    \begin{equation}\label{eq:angular-barrier}
        W+4(1-\eps)\Gamma>2+2\sigma .
    \end{equation}
\end{lemma}
\begin{proof}
    Put $\delta=1-P$ and $D=(1+\eps)^2-P^2$. We have
    $2\eps<G_1<2/3$ by \eqref{eq:Wzero} and \cref{lem:sharpsum},
    and $2\eps<\delta$ by \cref{lem:upperproduct}.
    Since $tK>\delta(2+P)$, we have $tK+P^2>1+\delta$.
    Use $DW=2tK$, $D\Gamma=2\eps(tK+P^2)$ and $\sigma=(1+\eps)/(1+\eps+P)$ to get
    \begin{align*}
       \tfrac D2\{W+4(1-\eps)\Gamma-2-2\sigma\}
       &=(1+4\eps(1-\eps))(tK+P^2)-(1+\eps)(1+\delta+2\eps)\\
       &>\eps\{1-6\eps+(3-4\eps)\delta\}>\eps(1-8\eps^2)>0 .\qedhere
    \end{align*}
\end{proof}

We next apply \cref{lem:sharpsum} to the equation for the trace weight.

\begin{lemma}\label{lem:newweight}
    The functions $\alpha$ and $\psi$ have the regularity and bounds stated in \cref{lem:radial}. Moreover,
    \begin{equation}\label{eq:loweralpha}
        G_1^2/4<\alpha<1/(4+\nu),\qquad
        E_{\mathrm{tan}}>\Theta/2\qquad (0<r<1).
    \end{equation}
\end{lemma}
\begin{proof}
    Expanding $xP>1$ at zero gives $B_1\ge w(0)>0$. Since $D_0=O(r^4)$,
    $\psi=D_0/A_*$ is smooth and even with $\psi(0)=0$. The simple pole of $x$
    gives smoothness at one.

    The radial change of variables supplies the integrating factor
    \[
       I=T(s(r))[\partial_r s(r)]^2=\frac{T_0}{x}(r/s)^{n-2}.
    \]
    Indeed $\partial_r s=s/(rx)$ and $h_T=3\beta-4Y$ give
    $\mathcal R\log I=h_T/x-2(e+\dot e)$. Thus \eqref{eq:aode} has the unique bounded solution
    \begin{equation}\label{eq:asolution}
       I(r)\alpha(r)=\int_r^1 I(r_1)(e+\dot e-2\psi)(r_1)\frac{\dd r_1}{r_1}.
    \end{equation}
    At one $I$ is $v^5$ times a smooth positive factor and $e+\dot e-2\psi=2/v+O(1)$.
    Thus $\alpha$ extends smoothly with $\alpha(1)=1/5$.
    At zero $I$ is positive and even and the source is smooth, even and $O(r^2)$.

    Set $\eta=1-3\beta_1/G_1$. Since $3p<2G_1$,
    $\nu=1-2b<\eta<1$. In the notation of \eqref{eq:normalized},
    \begin{equation}\label{eq:newweight}
       -\partial\log I=2+(1+\eta)G_1,\qquad
       -\partial(I\alpha)=IH,\qquad H=G_1-2\beta_1u .
    \end{equation}
    As $2u<2-b<(3+\eta)/2$,
    \[
       1>H/G_1=1-\tfrac23(1-\eta)u>\tfrac12+\eta/3 .
    \]
    Now $3G_1<2$ gives $-\partial I>(4+\nu)IH$. In the other direction,
    \cref{lem:sharpsum} gives
    \[
       \frac{-\partial(IG_1^2)}{IG_1}<2+(\eta-1/2)G_1^2
         <2+4\eta/9<4H/G_1 .
    \]
    Integrate both inequalities from $r$ to one against $(2Y/x)\dd r/r$.
    Since $\nu$ increases and $I(1)=0$, \eqref{eq:newweight} gives
    \[
       \tfrac14 I(r)G_1^2(r)<I(r)\alpha(r)<\frac{I(r)}{4+\nu(r)}
       \qquad (0\le r<1).
    \]
    Finally $\Theta=e^2u/b$ and $\psi=e u$ give
    $E_{\mathrm{tan}}=\Theta(1-bu/\gamma)>\Theta(1+2\sigma^2)/3>\Theta/2$
    since $\gamma>3/4$.
\end{proof}

\subsection{An upper bound for the term containing the dimension}
Write $D_x=x\partial_x=k^{-1}\partial$. Put
\begin{equation*}
    C=(a-1)\{\nu+h(x+3b)\},\qquad
    \Pi_*=\mathcal Z^2+C,\qquad F=\Pi_*/b-(N+3)u .
\end{equation*}
The equations for $W$ and $h$ become
\begin{equation}\label{eq:factorODE}
    D_x W=\frac Wa(W-2a-2bh+\Gamma),\qquad
    A_*aD_x h+F=(a-1)h+\eps W\Gamma/b.
\end{equation}
Indeed $W=1/p$ gives the first equation by \eqref{eq:firstnorm}.
Use it to differentiate $a+b=WG_1$. Since $2(a+b)-3=\beta(2h-b)$
and $b(1+\beta u)=1-ab$, we get
\begin{equation*}
    aD_x(a+b)+\mathcal Z^2=\eps W\Gamma+(N+3)bu+(1-ab)(2h-b).
\end{equation*}
Now $D_x(a+b)=\beta D_xh+xh-\sigma b$. The second equation follows from
$x+2b-2=\beta\sigma$ and the factorization
\begin{equation*}
    a(xh-\sigma b)-(1-ab)(2h-b)=a\{(x+2b)h-b\}-(2h-b)
      =(a-1)\{\nu+(x+2b)h\}=C-\nu h^2 .
\end{equation*}

\begin{proposition}\label{prop:linearN}
    For $0<r<1$ we have $F>0$, or equivalently
    \begin{equation}\label{eq:orderreduced}
        (N+3)b u<\Pi_* .
    \end{equation}
\end{proposition}
\begin{proof}
    Put $X=xh$, so $a=X+u=1+eX$. By \cref{prop:threehalf,thm:Dpositive,lem:sharpsum},
    $0<X<a$ and $\mathcal Z=W-a-b>(a+b)/2$. Write
    \[
       F=(x+1)\mathcal Z^2+\beta^2h+(x^3+2x-3)h^2-(N+3)u .
    \]
    In $D_xF$, the coefficient of $-F$ contributed by $D_xh$ in
    \eqref{eq:factorODE} is $\Phi=(\partial_hF)/(A_*a)$, with $x,W$ fixed in $\partial_h$.
    Since $\nu^2+4b^2\ge(\nu+2b)^2/2=1/2$, $N\ge1$ and $\nu=\sigma e$,
    \[
       \nu(a\Phi+2\mathcal Z)=\nu^2+(N+3)b^2+2\nu X(1+3by)
           \ge\tfrac12+2\sigma(a-1)>a/2 .
    \]
    Using $2\nu X+\sigma(3+2y^2)X^2=2\nu aX+(1+3b)X^2$, we get
    \begin{align*}
       b(D_xF+\Phi F)
       &=\sigma\mathcal Z^2+2\nu aX+(1+3b)X^2+2\mathcal Z(\sigma b-X+D_xW)\\
       &\quad+\Phi(\nu h^2+\eps W\Gamma).
    \end{align*}
    Write $q=a+b$, so $W=\mathcal Z+q$. By \eqref{eq:factorODE},
    \eqref{eq:angular-barrier} and $b(a-1)=\nu h$,
    \begin{align*}
       4(aD_xW-\eps W\Gamma)
       &>W(3W-8a-8bh+2+2\sigma)\\
       &=3(\mathcal Z^2-q^2)+(4u-2\nu a)W .
    \end{align*}
    Multiply the identity for $b(D_xF+\Phi F)$ by $2a/\mathcal Z$.
    The earlier bound $\Phi>1/(2\nu)-2\mathcal Z/a$ combines the angular
    term with $4aD_xW$ in precisely the form just estimated, with
    $a\eps W\Gamma/(\nu\mathcal Z)>0$ to spare.
    Apply $v^2/\mathcal Z\ge2v-\mathcal Z$ for $v=X,a$.
    With $B=4b-y^2\in(0,2)$, substitution of $X=a-u$ and $q=a+b$ gives
    \begin{align*}
       \frac{2ab}{\mathcal Z}(D_xF+\Phi F)
       &>(2+6b+y^2)a(2X-\mathcal Z)+4\nu X(2a-\mathcal Z)+2\sigma a\mathcal Z\\
       &\quad+4a(\sigma b-X)-4\nu h^2+3(\mathcal Z^2-q^2)+(4u-2\nu a)W\\
       &=3(\mathcal Z-a)^2+Ba\mathcal Z-3b(2a+b-2)\\
       &\quad+4\sigma u(2\mathcal Z-a)+2\nu ehu .
    \end{align*}
    The last two terms are positive since $2\mathcal Z>a+b$.
    As $ya=1-eu$ and $e=\nu/\sigma$, we have $1-(ya)^2>\nu^2u^2/\sigma$.
    Hence $4b\sigma=1-\nu^2$ and Cauchy--Schwarz give
    \[
       Ba^2-4b(2a+b-2)
       =4\nu^2h^2/b+1-(ya)^2-\nu^2
       >\nu^2(h^2/b+u^2/\sigma-1)\ge0 .
    \]
    Using $a\mathcal Z+(\mathcal Z-a)^2=(\mathcal Z-a/2)^2+3a^2/4$ yields
    \begin{equation}\label{eq:Fder}
       \frac{2ab}{\mathcal Z}(D_xF+\Phi F)>
       (3-B)(\mathcal Z-a)^2+B(\mathcal Z-a/2)^2>0 .
    \end{equation}
    Finally $F$ stays bounded as $x\downarrow1$ by $W<1+3x$ and $0<h<1$.
    Since $\partial_hF=N+3+O(x-1)$, we have $\Phi\sim(N+3)/(2(x-1))$.
    Hence a positive factor satisfying $D_x\log\mu=\Phi$ tends to zero there.
    Thus $\mu F$ increases from zero, proving \eqref{eq:orderreduced}.
\end{proof}

\subsection{Reduction of the mixed coefficient}\label{sec:mixed}
We now prove a lower bound for $E_{\mathrm{mix}}$ on $0<r<1$. The first step is to eliminate the radial derivatives in \eqref{eq:hatEs}.

Retain $F$ from the preceding subsection. Recall that
\begin{equation*}
    y=1/x,\quad e=1-y=\beta y,\quad b=\frac{y}{1+y},\quad
    \nu=\beta b,\quad A_*=\frac{\beta}{b}=\frac{e}{yb}.
\end{equation*}
By \cref{prop:threehalf,thm:Dpositive,lem:sharpsum} and \eqref{eq:orderreduced},
\begin{equation}\label{eq:arcdata}
    b/2<h<1,\qquad W>\tfrac32(a+b)>\tfrac94,\qquad
    \Pi_*>(N+3)bu,\qquad N\geq1.
\end{equation}
In the rest of the proof, write $S=1+b$, $q=a+b=S+\beta h$ and
\begin{equation}\label{eq:MDV}
   \mathcal V=eh+(2-3b)u,\qquad
   B_*=\frac{ny^2}{1+N\alpha y^2}.
\end{equation}

\begin{lemma}\label{lem:mixed-estimate}
    For $0<r<1$, the mixed coefficient in \eqref{eq:hatEs} satisfies
    \begin{equation}\label{eq:shorttest}
       \begin{aligned}
       \frac{E_{\mathrm{mix}}}{A_*^2}
       &>W(W-2S)-(1+\nu y^2)\eps W\Gamma-B_*\mathcal V^2\\
       &\quad+y+5b^2+3e^2(\sigma q+bah)+2eb^2h-\tfrac83yb^2u^2 .
       \end{aligned}
    \end{equation}
\end{lemma}
\begin{proof}
    We use $\delta$ as defined in \eqref{eq:correction}. In $S_r+S_t+\dot\lambda_*$ the terms in $\dot\beta$ from $h_T$ and $3\beta$ cancel. Indeed,
    $\dot Y=2(1+\eps)Y(1+Y)$, so \eqref{eq:otS} and \eqref{eq:sr} give
    \begin{equation*}
        S_r+S_t+3\dot\beta=4Y^2-4\eps^2Y(1+Y).
    \end{equation*}
    By \eqref{eq:correction} and $\psi=eu$,
    \begin{equation*}
        \frac{\lambda_*}{A_*}=1+b-e^2(1-bu),\qquad
        \frac{\delta}{yA_*}=\mathcal V,\qquad
        \lambda_*-3\beta=e^2(1+\beta u).
    \end{equation*}
    Using $\dot e=yA_*a$, $\dot\beta=xA_*a$ and $2Y=A_*W$, we obtain
    \begin{equation*}
        \frac{\Xi}{A_*^2}
        =W^2-2\frac{\lambda_*}{A_*}W-\eps W\Gamma+y^2\nu b\dot u+T(h),
    \end{equation*}
    where $\delta=\beta e+\psi+\lambda_*-3\beta$ gives
    \begin{align*}
        A_*^2 T(h)&=(2-e^2)(A_*a-2\beta)+3\beta^2
        +eu\{A_*a(2e+x+1)-(x+3)\beta e\}.
    \end{align*}
    Since $a-2b=\beta(b+h)$ and $e/A_*=yb$, this reduces to
    \begin{align*}
        T(h)&=(2-e^2)b(b+h)+3b^2+yu\{a(1+2be)-eb(1+2b)\}\\
            &=y+5b^2+2eyb^2h+e(1+2be)hu .
    \end{align*}
    Here $b(2-e^2)=y+eyb$ and the braces equal $1+\nu be+\beta h(1+2be)$.
    Now $b\dot u=bF-\nu h^2-\eps W\Gamma$ by \eqref{eq:factorODE}. Since $y\nu=eb$,
    \[
       3e^2bhq+2eyb^2h-y^2\nu^2h^2=3be^2ah+2eb^2h+e^2b^2hu .
    \]
    Thus by \eqref{eq:hatEs} the left side of \eqref{eq:shorttest} minus its right side is
    \begin{equation}\label{eq:mixedremainder}
       \begin{aligned}
       &2e^2(\sigma+bh)(W-3q/2)+e\{1+be(2+b)\}hu\\
       &\qquad+y^2\nu bF+2yb^2u^2\left(\frac43-\frac1\gamma\right)>0
       \end{aligned}
    \end{equation}
    by \eqref{eq:arcdata}, $F>0$ and $\gamma>3/4$.
\end{proof}

\subsection{Positivity of the mixed coefficient}
\begin{proof}[Completion of the proof of \cref{lem:radial}]
    We estimate the angular and trace terms in \eqref{eq:shorttest} separately.
    For the angular term, $2\eps W<q-3b=a-2b$ by \eqref{eq:Wzero} and
    $2\eps<1-P<e$ by \cref{lem:upperproduct}. Since $A_*=e/(yb)$,
    \[
       2\Gamma=2\eps W+4\eps/A_*<a-2b+2yb=a-2\nu y<x .
    \]
    Thus $2(1+\nu y^2)\Gamma<a-\nu y=q-b-be$. Multiplying by $2\eps W$ gives
    \begin{equation}\label{eq:quantitative-mixed}
       4(1+\nu y^2)\eps W\Gamma<(q-3b)(q-b).
    \end{equation}

    For the trace term, note that $2-3b=(2-y)/(1+y)$ and
    \begin{equation*}
        y^{-2}-\frac14-\frac{(2-3b)^2}{b}
        =\frac{(2-y)(2-5ey)}{4y^2(1+y)}>0.
    \end{equation*}
    Since $G_1=q/W$, \eqref{eq:loweralpha} gives
    \begin{equation}\label{eq:twocaps}
       \frac1{B_*}=\alpha+\frac{y^{-2}-\alpha}{N+1}
       >\frac{q^2}{4W^2}+\frac{(2-3b)^2}{(N+1)b}.
    \end{equation}
    Apply Cauchy--Schwarz to $\mathcal V=eh+(2-3b)u$ with the two summands
    on the right, then to $W=\mathcal Z+q$ with weights $1/3$ and $2/3$. This gives
    \begin{equation}\label{eq:Youngtrace}
       B_*\mathcal V^2<\frac{4e^2h^2}{q^2}W^2+(N+1)bu^2,\qquad
       W^2\le3\mathcal Z^2+\tfrac32q^2 .
    \end{equation}
    Now $(N+1)bu<\mathcal Z^2+C-2bu$ and $W(W-2S)=\mathcal Z^2-q^2+2\beta hW$.
    Since $4e^2\le\beta$ and $q^2>4\beta h$, the coefficient of $\mathcal Z^2$
    below exceeds $h/4$. Thus $\mathcal Z>q/2$ and $W>3q/2$ give
    \begin{equation}\label{eq:singleM}
       \begin{aligned}
       W(W-2S)-B_*\mathcal V^2
       &>(h-12e^2h^2/q^2)\mathcal Z^2-q^2+2\beta hW-6e^2h^2-u(C-2bu)\\
       &>-\tfrac34q^2+3\beta hq-9e^2h^2-u(q^2/4+C-2bu).
       \end{aligned}
    \end{equation}

    To finish, keep $u=1-h$ as a factor and separate the constant term in
    \[
       q^2/4+C=S^2/4+\beta h\{\tfrac32\sigma+(1+3b+5\beta/4)h\}.
    \]
    Write $J=2b-8yb^2/3>0$. Since $S^2/4+2eb^2-J=(1-3b)^2/4+2yb^2/3>0$,
    \[
       Ju^2+(S^2/4+2eb^2)h>J(u^2+h)=J(1-hu)\ge3J/4 .
    \]
    Insert \eqref{eq:quantitative-mixed} and \eqref{eq:singleM} into \eqref{eq:shorttest}.
    The terms quadratic and linear in $q$ combine as
    \[
       -\tfrac34q^2+3\beta hq-\tfrac14(q-3b)(q-b)
          =2q^2-(3+2b)q-\tfrac34b^2 .
    \]
    Use $q=S+\beta h$, $e^2\sigma+bey a=\nu(1-eyu)$ and the bound above to get
    \begin{equation}\label{eq:baseM}
       \begin{aligned}
       \frac{E_{\mathrm{mix}}}{A_*^2}&>m+\beta hQ,\\
       m&=-S+y+17b^2/4+3e^2\sigma S-S^2/4+3J/4\\
        &=\tfrac74\nu^2+y\{\nu^2+(b-\nu)^2\}>0,\\
       Q&=2+2\nu-3\nu eyu-\tfrac32\sigma u-(1+3b)hu+\{\beta(2-5u/4)-9ey\}h .
       \end{aligned}
    \end{equation}
    Here the second expression for $m$ uses $\nu=1-2b$ and $y(1-b)=b$.
    In $Q$ use $2\sigma=1+\nu$, $2b=1-\nu$ and $\beta>2\nu$ to obtain
    \[
       Q>\tfrac54u+2h-\tfrac52hu+
         \nu\{(\tfrac54-3ey)u+(6-u)h\}-9eyh .
    \]
    Since $ey\le1/4$, $2\nu>e$ and $9ey-5e/2=13e/2-9e^2\le169/144<5/4$,
    \begin{equation}\label{eq:tangent-inc}
       Q>\tfrac54u+\tfrac34h-\tfrac52hu\ge\tfrac34-\tfrac58=\tfrac18 .
    \end{equation}
    This proves $E_{\mathrm{mix}}>0$.
    The remaining assertions follow from \cref{lem:newweight}.
\end{proof}
\Cref{lem:radial,prop:completion} now give \eqref{eq:transport-bound} and its equality criterion, completing the proofs of \cref{thm:highdim,thm:main}.

\clearpage
\appendix

\section{The center of mass and the choice of axes in the plane}\label{sec:centering}
In this appendix, we choose the center and the coordinate axes simultaneously for the planar trial functions used in Appendix~\ref{sec:planar}. This allows us to apply \eqref{eq:minmax} to each trial function separately.

\begin{lemma}\label{lem:frame-general}
    Let $\Omega\subset\R^2$ be a bounded open set and $P=(P_1,P_2)\colon\R^2\to\R^2$ a bounded continuous odd map satisfying $\xi_i P_i(\xi)>0$ whenever $\xi_i\ne0$, $i=1,2$. For real functions $v_1,v_2\in L^2(\Omega)$ with $v_1\not\equiv0$, there is a positively oriented orthonormal coordinate system $\xi$ such that
    \begin{equation}\label{eq:frame-general}
        \int_\Omega P_1(\xi)v_1^2\dd x=\int_\Omega P_2(\xi)v_1^2\dd x
        =\int_\Omega P_2(\xi)v_1v_2\dd x=0.
    \end{equation}
    Moreover, both $P_1(\xi)v_1$ and $P_2(\xi)v_1$ are nonzero.
\end{lemma}
\begin{proof}
    Identify $\R^2$ with $\C$, take $R>\sup_{x\in\Omega}|x|$ and set
    \begin{equation*}
        \Sigma=\{(p,y)\in\C^2:\max(\|p\|_\infty,|y|)=1\},\qquad
        \xi_{p,y}(x)=yx-Rp,
    \end{equation*}
    where $\|p\|_\infty=\max(|\Re p|,|\Im p|)$. Radial projection gives an odd
    homeomorphism $\Sigma\to S^3$. The three integrals in \eqref{eq:frame-general}
    with $\xi=\xi_{p,y}$ give a continuous odd map $\Sigma\to\R^3$ by dominated
    convergence. At a zero given by Borsuk--Ulam \cite[Cor.~2B.7]{Hatcher},
    we must have $\|p\|_\infty<1$. Otherwise one coordinate of $\xi_{p,y}$,
    and hence the corresponding $P_i$, has constant strict sign on $\Omega$.
    Thus $|y|=1$ and $\xi_{p,y}(x)=y(x-R\bar y p)$ gives positively oriented orthonormal coordinates centered at $R\bar y p$.
    Each $P_i(\xi)$ vanishes only on a line, proving the last assertion.
\end{proof}

\section{An independent proof of the planar Payne--P\'olya--Weinberger conjecture}\label{sec:planar}
In this appendix, we give an independent proof of \cref{thm:main} for $n=2$ by deforming the two Ashbaugh--Benguria trial functions in opposite directions.

Recall that $\lambda_1(\D)=\jzd$ and $\lambda_2(\D)=\lambda_3(\D)=\jod$. We use the definition of $H^1$-capacity in \eqref{eq:intro-capacity} and the convention on zero extensions in \Cref{subsec:variational}. Throughout this appendix, $\E_\mu$ denotes the shifted Dirichlet quadratic form in \eqref{eq:energy} with $n=2$. We shall use the variational characterization \eqref{eq:minmax} and the standard truncation properties of Sobolev functions \cite[Chs.~5, 6]{Evans}.

\begin{theorem}[Planar Payne--P\'olya--Weinberger sum conjecture]\label{thm:planar}
    Let $\Omega\subset\R^2$ be a bounded connected open set. Then its Dirichlet eigenvalues, counted with multiplicity, satisfy
    \begin{equation}\label{eq:planar}
        \frac{\lambda_2(\Omega)+\lambda_3(\Omega)}{\lambda_1(\Omega)}\leq2\,\jratio.
    \end{equation}
    Moreover, equality holds if and only if $\Omega$ agrees with a disk up to a set of zero $H^1$-capacity, in the sense that there exists a disk $B\subset\R^2$ such that $\capH(\Omega\triangle B)=0$.
\end{theorem}

We first deduce \cref{thm:planar} from the following comparison of shifted Dirichlet quadratic forms. The proof of the comparison is given in Subsections~\ref{subsec:planar-comp}--\ref{subsec:planar-sign}.

\begin{lemma}[Comparison lemma]\label{lem:comp}
    For each $q\in\Bigl[0,\qmax\Bigr]$, set $e_1=-q$ and $e_2=q$. There exists a bounded odd Lipschitz map $P=(P_1,P_2)\colon\R^2\to\R^2$ satisfying $\xi_i P_i(\xi)>0$ whenever $\xi_i\ne0$ ($i=1,2$), such that
    \begin{equation}\label{eq:form}
        \sum_{i=1}^2\E_{\jod+\jdiff e_i}(P_i v)\leq\E_{\jzd}(v)
        \qquad\text{for all }v\in H^1(\R^2).
    \end{equation}
    If equality holds in \eqref{eq:form} for some $v\ne0$, then $q=0$ and $v=0$ a.e.\ outside $\D$.
\end{lemma}

\begin{proof}[Proof of \cref{thm:planar}]
    Assuming \cref{lem:comp}, we divide the proof into three steps. At each scale, we use the Dirichlet eigenbasis $\{u_i\}_{i\geq1}$ of \Cref{subsec:variational}, with $u_1>0$ in $\Omega$.

    \medskip
    \noindent\textbf{Step 1. An a priori bound for the third eigenvalue.}\quad
    We prove $\lambda_3(\Omega)\leq K_2\lambda_2(\Omega)$
    (see also \cite{AshbaughBenguria1993Nodal}). Scale so that $\lambda_2(\Omega)=\jzd$.
    Since $u_2\perp u_1$, both $u_2^\pm=\max\{\pm u_2,0\}$ are nonzero.
    Testing the eigenvalue equation gives $\E_{\jzd}(u_2^\pm)=0$.
    Apply \cref{lem:comp} at $q=0$ and \cref{lem:frame-general} with
    $(v_1,v_2)=(u_2^+,0)$. By \eqref{eq:form}, some $w=P_i u_2^+\ne0$
    satisfies $w\perp u_2^+$ and $\E_{\jod}(w)\leq0$.
    By truncation, $u_2^-$ is orthogonal to both $u_2^+$ and $w$ in $L^2$
    and in Dirichlet energy. Also,
    \begin{equation*}
        \int_\Omega\nabla w\cdot\nabla u_2^+\dd x
        =\int_\Omega\nabla w\cdot\nabla u_2\dd x
        =\jzd\int_\Omega w u_2\dd x=0.
    \end{equation*}
    Hence the Rayleigh quotient on the span of these three functions is
    at most $\jod$, proving the claim by \eqref{eq:minmax}.

    \medskip
    \noindent\textbf{Step 2. The sharp sum inequality.}\quad
    Scale so that $\lambda_1(\Omega)=\jzd$. For any admissible $q$, apply
    \cref{lem:frame-general} to $P$ in \cref{lem:comp} with $(v_1,v_2)=(u_1,u_2)$.
    Then $P_i u_1\perp\Span\{u_1,\ldots,u_i\}$ for $i=1,2$. Thus
    \eqref{eq:minmax}, \eqref{eq:form} and $\E_{\jzd}(u_1)=0$ give
    \begin{equation}\label{eq:key-ineq}
        \bigl(\lambda_2(\Omega)-\jod+\jdiff q\bigr)\|P_1 u_1\|_2^2
        +\bigl(\lambda_3(\Omega)-\jod-\jdiff q\bigr)\|P_2 u_1\|_2^2\leq0.
    \end{equation}
    Since both norms are positive, taking $q=0$ gives $\lambda_2(\Omega)\leq\jod$.
    If $(1+K_2)\lambda_2(\Omega)<2\jod$, Step~1 gives strict inequality in \eqref{eq:planar}. Otherwise
    \begin{equation*}
        q=\frac{\jod-\lambda_2(\Omega)}{\jdiff}\in\Bigl[0,\qmax\Bigr]
    \end{equation*}
    makes the first coefficient zero. The second is then $\lambda_2(\Omega)+\lambda_3(\Omega)-2\jod$, proving \eqref{eq:planar}.

    \medskip
    \noindent\textbf{Step 3. Characterization of equality.}\quad
    Suppose that equality holds in \eqref{eq:planar} under the normalization $\lambda_1(\Omega)=\jzd$. For the choice of $q$ in Step~2, equality holds in \eqref{eq:key-ineq} and hence in \eqref{eq:form} with $v=u_1$. By \cref{lem:comp}, $q=0$ and $u_1=0$ a.e.\ outside $\D$ in the coordinates given by \cref{lem:frame-general}.

    Since $u_1>0$ in $\Omega$ and $\Omega$ is open, this forces $\Omega\subset\D$.
    Now $\lambda_1(\Omega)=\lambda_1(\D)$, so $\capH(\Omega\triangle\D)=0$
    by the observation after \eqref{eq:minmax}. Conversely, that observation
    gives equality of all eigenvalues for any domain agreeing with a disk up
    to a set of zero capacity. The conclusion is invariant under similarities.
\end{proof}

\subsection{The comparison of quadratic forms}\label{subsec:planar-comp}
To prove \cref{lem:comp}, write $X_i=\eta_i^2$, $t=X_1+X_2=|\eta|^2$ and $h=1-t$.
Primes denote $t$-derivatives. On $\D=\{t<1\}$ we use the eigenfunctions
\begin{equation}\label{eq:disk-eigs}
    z(t):=J_0\bigl(\jz\sqrt{t}\bigr),\qquad
    U_i(\eta):=\eta_i Y(t),\qquad
    Y(t):=c\,\frac{J_1\bigl(\jo\sqrt{t}\bigr)}{\sqrt{t}},
\end{equation}
where $c>0$ is chosen so that $(Y/z)(1)=1$ by continuity.
For $Z=z,Y$, take $(x,\mu)=(1,\jzd/4),(2,\jod/4)$, respectively. Then
\begin{equation*}
    tZ''+xZ'+\mu Z=0,\qquad a_Z:=-Z'/Z-1/h,\qquad a_Z(1)=x/2,
\end{equation*}
where the last equality follows from $Z''(1)=-xZ'(1)$ at the simple zero.
Consequently $M:=(z/Y)^2$ satisfies $M(1)=M'(1)=1$. Set
\begin{equation}\label{eq:W-E}
    W(t):=z^2-tY^2=Y^2 h^2 E,\qquad E(t):=\frac{M(t)-t}{h^2}.
\end{equation}
Since $Y$ has a simple zero at one and $E>0$ by \cref{lem:taylor-pos},
$W$ vanishes to order four there.

Fix $q\in\Bigl[0,\qmax\Bigr]$ and set $e_1=-q$ and $e_2=q$. For $i=1,2$, define $\xi_i=\xi_i(\eta_i)$ to be the odd, strictly increasing function satisfying
\begin{equation}\label{eq:change}
    \left(\frac{\dd\eta_i}{\dd\xi_i}\right)^2=s_i(\eta_i):=1+e_i\bigl(\alpha+\beta\min\{X_i,1\}\bigr),
\end{equation}
where
\begin{equation}\label{eq:alpha-beta}
    d:=\jod-\jzd,\qquad\beta:=\frac{d}{6d-11},\qquad \alpha:=5\beta.
\end{equation}
By \eqref{eq:zeros}, $q<23/32$ and $\beta<71/338$, so $|\beta e_i|<29/192$ and $|s_i-1|<29/32$. Thus $\eta\mapsto\xi(\eta)$ is bi-Lipschitz. In the $\xi$-coordinates, we write $t=|\eta(\xi)|^2$. Set $\partial_i:=\partial_{\eta_i}$ and $\J:=(s_1s_2)^{-1/2}$, so that $\dd\xi=\J\dd\eta$. Define $P=(P_1,P_2)$ by
\begin{equation}\label{eq:P-def}
    P_i(\xi):=
    \begin{cases}
        U_i(\eta)/z(t)=\eta_i Y(t)/z(t),&t<1,\\
        \eta_i/\sqrt{t},&t\geq1.
    \end{cases}
\end{equation}
The two expressions agree at $t=1$ by the normalization $(Y/z)(1)=1$. Thus $P$ is a bounded odd Lipschitz map, and $\xi_i P_i(\xi)>0$ whenever $\xi_i\ne0$.

\begin{proposition}\label{prop:reduction}
    Set
    \begin{equation*}
        w(\eta):=\sum_{i=1}^2 e_i X_i,\qquad
        N(t):=d tY^2-\jzd W,\qquad
        R(t):=\frac{N-2(W'+Y^2)}{t},
    \end{equation*}
    and define
    \begin{equation}\label{eq:f-def}
        f(t):=\alpha R+\beta(N-Y^2)-d Y^2.
    \end{equation}
    Then $f(t)=O(h^3)$ as $t\to1^-$, and the functions
    \begin{equation}\label{eq:p-chi}
        p(t):=\frac{\int_t^1 f(s)\dd s}{2W(t)},\qquad
        \chi(t):=\frac{4\beta^2}{5}t^4h,\qquad
        m_i(t):=p(t)+e_i\chi(t)
    \end{equation}
    are smooth on $[0,1]$. For $v\in H^1(\R^2)$, set $g(\eta):=v\bigl(\xi(\eta)\bigr)/z(t)$ on $\D$. Then
    \begin{equation}\label{eq:main-decomp}
        \begin{aligned}
            &\sum_{i=1}^2\E_{\jod+d e_i}(P_i v)-\E_{\jzd}(v)
            \leq-\tfrac34\int_{\{t>1\}}v^2\dd\xi \\
            &\qquad\qquad+q^2\int_\D\J Wg^2\sum_{i=1}^2 X_i\left[D(t)+\frac{m_i(m_i-\beta)}{s_i}\right]\dd\eta,
        \end{aligned}
    \end{equation}
    where $D(t):=2(tW\chi)'/(tW)$.
\end{proposition}

\begin{proof}
    In the $\eta$-coordinates put $T=zD^2z-\sum_j U_jD^2U_j$.
    By the eigenvalue equations, $\operatorname{tr}T=\jod tY^2-\jzd z^2=N$.
    Since $D^2\phi(t)=2\phi'I+4\phi''\eta\otimes\eta$, the tangential eigenvalue
    is $2zz'-2tYY'=W'+Y^2$. Thus $T=(W'+Y^2)I+R\,\eta\otimes\eta$ by symmetry.
    In $\xi(\D)$ we have $\partial_{\xi_i}=\sqrt{s_i}\,\partial_i$ and
    \begin{equation*}
        \Delta_\xi-\Delta_\eta=\sum_i e_i\big[(\alpha+\beta X_i)\partial_{ii}
        +\beta\eta_i\partial_i\big].
    \end{equation*}
    Using $\sum_i e_i=0$, $\sum_i e_i X_i^2=tw$ and $2W'+Y^2+tR=N-Y^2$, we get
    \begin{equation}\label{eq:op-diff}
        \begin{aligned}
            &z(\Delta_\xi+\jzd)z-\sum_j U_j(\Delta_\xi+\jod+d e_j)U_j\\
            &\quad=\sum_i e_i\big[(\alpha+\beta X_i)T_{ii}+\beta X_i W'-d U_i^2\big]
            =wf .
        \end{aligned}
    \end{equation}
    Since $W=O(h^4)$ and $Y$ has a simple zero at $1$, the limits of
    $N/Y^2$ and $R/Y^2$ are $d$ and $d-2$, respectively.
    Thus $f/Y^2$ vanishes at $1$ since $\alpha(d-2)+\beta(d-1)=\beta(6d-11)=d$ by \eqref{eq:alpha-beta}. Analyticity gives
    $f=O(h^3)$, so $p$ is smooth up to $1$ since $W/h^4$ is positive there.
    At $0$ the singularity of $R$ is removable by isotropy of $T(0)$.

    Take $v\in C_c^\infty(\R^2)$. For $t>1$ we have $|P|=1$, $s_1\le1$ and
    $s_2\le1+\beta q(5+X_2)$. Since $X_1\le t$,
    \begin{equation*}
        \sum_i|\nabla_\xi P_i|^2=\frac{s_1 X_2+s_2 X_1}{t^2}
        \le 1+5\beta q+\beta qP_2^2 .
    \end{equation*}
    In the potential $d(1-q+2qP_2^2)$ the last term absorbs $\beta qP_2^2$.
    Since $1/[d(1-q)]\le1/\jzd+2/d$, the coefficient of $v^2$ is at most
    \begin{equation*}
        1+5\beta q-d(1-q)<1+5\cdot\tfrac{29}{192}-(9/52+16/71)^{-1}<-\tfrac34 .
    \end{equation*}

    Inside $\xi(\D)$ write $v=gz$, $P_i v=gU_i$, with $g,U_i,z$ evaluated
    at $\eta(\xi)$. By the product rule and \eqref{eq:op-diff}, the integrand
    on the left of \eqref{eq:main-decomp} is
    \begin{equation*}
        I=wfg^2-W|\nabla_\xi g|^2-\tfrac12\Div_\xi(g^2\nabla_\xi W).
    \end{equation*}
    To cancel $wf$, set $c_i=e_i m_i=e_i p+q^2\chi$ and $F_i=\eta_i c_i/\sqrt{s_i}$.
    Since $2(Wp)'=-f$,
    \begin{align*}
        \Div_\xi(WF)
        &=\sum_i\bigl[\partial_i(W\eta_i c_i)-\beta e_i X_i c_i W/s_i\bigr]\\
        &=-wf+q^2 W\left(tD-\beta\sum_i X_i m_i/s_i\right).
    \end{align*}
    Completing the square gives the pointwise identity
    \begin{equation}\label{eq:int-raw}
        \begin{aligned}
            I&=q^2 Wg^2\sum_i X_i\left[D+\frac{m_i(m_i-\beta)}{s_i}\right]
             -W|\nabla_\xi g-gF|^2\\
            &\quad-\Div_\xi\bigl[g^2(WF+\tfrac12\nabla_\xi W)\bigr].
        \end{aligned}
    \end{equation}
    On $t=1-\eps$, the field in the divergence is $O(h)$ because $F$ is bounded,
    $g=O(h^{-1})$ and $\nabla_\xi W=O(h^3)$. These curves have uniformly bounded
    length since $\xi$ is Lipschitz. Dropping the nonpositive square, integrating
    over $t<1-\eps$ and letting $\eps\downarrow0$ gives \eqref{eq:main-decomp}
    after the change $\dd\xi=\J\dd\eta$.

    Finally, $Wg^2=\bigl((1-|P|^2)v^2\bigr)\circ\xi$ and $D$ is bounded on $[0,1]$. Since each $P_i$ is bounded and Lipschitz, \eqref{eq:main-decomp} extends by density to all $v\in H^1(\R^2)$.
\end{proof}

The exterior term in \eqref{eq:main-decomp} controls the mass on $\{t>1\}$ even at $q=0$.
It remains to show
\begin{equation}\label{eq:goal-sign}
    s_i D<m_i(\beta-m_i)\qquad(0<t<1,\ i=1,2).
\end{equation}

\subsection{Properties of the radial functions and the comparison ODE}\label{subsec:planar-rad}
Since $tW\chi=(4\beta^2/5)(W/h^4)(th)^5$, the symmetry of $th$ gives a natural
division at $t=1/2$ once $W/h^4$ is decreasing. We shall prove for $0<t<1$
\begin{equation}\label{eq:radial-bounds}
    E>0,\qquad B:=-hW'/W\geq4+h,\qquad
    t<m_i/\beta<\tfrac14+\tfrac65t .
\end{equation}
We first estimate the Bessel zeros using the same endpoint data that will
control the radial functions.

\begin{lemma}\label{lem:zeros}
    The first positive zeros of $J_0$ and $J_1$ satisfy
    \begin{equation}\label{eq:zeros}
        \tfrac{52}9<\jzd<\tfrac{81}{14},\qquad
        \tfrac{44}3<\jod<\tfrac{720}{49},\qquad
        \tfrac{71}8<d<\tfrac{107}{12}.
    \end{equation}
\end{lemma}

\begin{proof}
    Set $a_{\nu,j}=j_{\nu,j}^2/j_{\nu,1}^2$ for $\nu\ge0$. By the Bessel product
    formula \cite[(10.21.15)]{DLMF},
    \begin{equation}\label{eq:uv-series}
        L_\nu(t):=-\frac{\dd}{\dd t}\log\bigl(t^{-\nu/2}J_\nu(j_{\nu,1}\sqrt t)\bigr)-\frac1h
        =\sum_{j\geq2}\frac{1}{a_{\nu,j}-t},
    \end{equation}
    with locally uniform convergence away from the poles. For $x=1,2$ write
    $a=a_Z=L_{x-1}$ as in \eqref{eq:disk-eigs}, so $4\mu=j_{x-1,1}^2$ in the radial equation.
    The secant slope $S=S_x=a(1)-a(0)$ and the endpoint derivatives
    $Q_i=a'(i)$, $R_1=a''(1)/2$ are related by a single moment sequence.
    With $w_j=a_{x-1,j}$, we have
    \begin{equation*}
        C_k=\sum_{j\ge2}\frac1{w_j^2}\left(\frac{w_j}{w_j-1}\right)^k,\qquad
        (C_0,C_1,C_2,C_3)=(Q_0,S,Q_1,Q_1+R_1).
    \end{equation*}
    Since $w_j/(w_j-1)>1$ varies with $j$, Cauchy--Schwarz gives
    $C_k^2<C_{k-1}C_{k+1}$ for $k=1,2$. Hence
    \begin{equation*}
        1<\frac S{Q_0}<r:=\frac{Q_1}S<\frac{Q_1+R_1}{Q_1}.
    \end{equation*}

    The radial equation gives $h(ta'-ta^2+xa-\mu)=2ta-x$. Matching coefficients at
    zero and one, using $a(1)=x/2$, yields
    \begin{align*}
        a(0)&=\mu/x-1, & Q_0&=\mu^2/(x^2(x+1))-1,\\
        3Q_1&=\mu-x-x^2/4, & 4R_1&=x^2/4-3Q_1=xS .
    \end{align*}
    Thus $S=x^2/(12r+4x)$ and $(x+1)Q_0/S=3r-2+S$.
    The bounds on $r$ become
    \begin{equation*}
        r(3r-2+S)>x+1,\qquad r(r-1)<x/4 .
    \end{equation*}
    Since $rS$ increases, so does $r(3r-2+S)$. At $r=1+x/6$
    it differs from $x+1$ by $x(x^2-6)/(9(x+2))<0$. Thus
    \begin{equation*}
        1+x/6<r<(1+\sqrt{1+x})/2,\qquad
        \tfrac3{56}<S_1<\tfrac1{18},\quad \tfrac8{49}<S_2<\tfrac16 ,
    \end{equation*}
    where we bounded the upper root by $11/9$ and $11/8$, respectively.
    Now use $4\mu=4x+2x^2-4xS_x$.
\end{proof}

For the radial factors in \eqref{eq:disk-eigs}, set
\begin{equation*}
    u=a_z,\qquad v=a_Y,\qquad k=M'/M=2(v-u),\qquad K=(1-k)/h.
\end{equation*}

\begin{lemma}\label{lem:taylor-pos}
    The Taylor series of $u,v,k,K,M$, and $E$ at $t=0$ have nonnegative coefficients and radii of convergence greater than $1$. In particular, $E$ is increasing and convex on $[0,1]$, and $E(t)\geq E(0)=M(0)>0$.
\end{lemma}

\begin{proof}
    We give a direct proof of the comparison of normalized zeros in \cite[Theorem~3.1]{AshbaughBenguria1992} in the case needed here.
    If $\mu\geq0$ and $j_{\mu+1,1}^2-j_{\mu,1}^2>2\mu+1$, then $a_{\mu+1,j}<a_{\mu,j}$ for $j\ge2$.
    Indeed the coefficient $j_{\mu,1}^2+(1/4-\mu^2)/r^2$ in the equation for
    $\sqrt r\,J_\mu(j_{\mu,1}r)$ increases with this change of order for $r\ge1$.
    Apply Sturm comparison from the common zero $r=1$.

    For $\mu=0$ the condition holds by \eqref{eq:zeros}. Thus $u=L_0$, $v=L_1$
    and $k=2(v-u)$ have positive Taylor coefficients, as does $M$ by $M'=kM$.
    Since $k(1)=M(1)=M'(1)=1$, Taylor's formula gives
    \begin{equation*}
        K(t)=\int_0^1 k'(1-sh)\dd s,\qquad
        E(t)=\int_0^1(1-s)M''(1-sh)\dd s.
    \end{equation*}
    All derivatives are therefore nonnegative on $[0,1]$. The functions are analytic
    for $|t|<a_{1,2}$ since the singularities at one are removable.
\end{proof}

\begin{lemma}\label{lem:E-B-bounds}
    Write $Q=9+5h=14-5t$. On $[0,1]$ we have
    \begin{equation}\label{eq:E-bounds}
        \tfrac{17}3<QE<6,\qquad B=2(1+hu)+\frac{1+tK}{E}\geq4+h .
    \end{equation}
\end{lemma}
\begin{proof}
    The endpoint formulas in the proof of \cref{lem:zeros} give
    \begin{align*}
        K(0)&=2(S_2-S_1)\in(3/14,7/30),&
        K'(0)&=K(0)+2u'(0)-2v'(0)>1/20,\\
        \kappa:=K(1)&=(d-7)/6\in(5/16,13/40),&
        K'(1)&=(10-d)/8<1/7 .
    \end{align*}
    Here $u'(0)>7/162$ and $v'(0)<1/8$ by \eqref{eq:zeros}.
    By convexity (\cref{lem:taylor-pos}), the tangents at zero and the chords give
    \begin{equation*}
        \tfrac1{24}<\frac{u-u(0)}t\le S_1<\tfrac1{18},\qquad
        \tfrac3{14}+\tfrac t{20}<K\le K_+:=\tfrac7{30}h+\kappa t .
    \end{equation*}
    In particular $3QK>7+2h$ by concavity of $Q(3/14+t/20)$.

    We compare $E$ with two multiples of $1/Q$. For $Lw=(2+hk)w-hw'$,
    the identities $M=t+h^2 E$ and $M'=kM$ give
    \begin{equation*}
        LE=1+tK,\qquad (h^2w/M)'=-(h/M)Lw .
    \end{equation*}
    Using $3QK>7+2h$ for the lower bound and $40K\le13-3h$,
    $Q(9-4h+h^2)\le81+9h$ for the upper bound gives
    \begin{align*}
        3Q^2L(E-17/(3Q))&=3Q^2-17\{(2+h)Q-5h\}+3QK(9-4h+2h^2/3)\\
                         &>3Q^2-17\{(2+h)Q-5h\}+(7+2h)(9-4h)=2h(11-9h),\\
        Q^2 L(6/Q-E)&=27-6h+5h^2-KQ(9-4h+h^2)\\
                     &\ge (27-114h+227h^2)/40>0 .
    \end{align*}
    Integrate up to one, where $h^2w/M$ vanishes and $2E(1)=1+\kappa$.

    Finally $W=Y^2h^2E$ gives the formula for $B$ by $LE=1+tK$.
    Use the chord of $E$ and the tangents to $K,u$ at one. Since $E(0)<3/7$
    and $2u'(1)<1/7$, we have
    \begin{equation*}
        1+tK-2E\ge h\{1-2E(0)-tK'(1)\}\ge h^2/7,\qquad 2u\ge1-h/7 .
    \end{equation*}
    As $E<1$, these bounds yield $B\ge4+h$.
\end{proof}

\begin{lemma}\label{lem:p-bounds}
    For $0<t<1$, the weights in \eqref{eq:p-chi} satisfy
    \begin{equation}\label{eq:p-bounds}
        t<m_i(t)/\beta<U(t):=\tfrac14+\tfrac65t .
    \end{equation}
\end{lemma}

\begin{proof}
    Write $m=m_i/\beta=\widehat p+\delta t^4h$, where $\widehat p=p/\beta$ and
    $\delta=4\beta e_i/5$, so $|\delta|<1/8$. We compare $m$ with both affine functions
    using $T=-h\frac{\dd}{\dd t}+B$. Since $tQ\le9$, $K<1/3$ and $2u\le1$,
    \eqref{eq:E-bounds} gives $t(B+1)\le t(3+h)+3tQ(1+tK)/17<6$. Hence
    \begin{equation*}
        |T(m-\widehat p)|=|\delta|t^3h\,|(B+1)t-4h|
        <\tfrac34t^3h\le\min\{3t^2/16,3th/4\}.
    \end{equation*}
    Substituting $W'/Y^2=-hEB$ from \eqref{eq:E-bounds} and $u(0)=\jzd/4-1$ into $R$ gives
    \begin{equation*}
        \frac{R}{Y^2}=d-2+2hK+4hE\left(1+h\,\frac{u-u(0)}t\right).
    \end{equation*}
    Set $A=10+h(10(u-u(0))/t-\jzd/2)$. Since $\alpha=5\beta$, the identity
    $2(Wp)'=-f$ gives $ET\widehat p=f/(2\beta hY^2)=EA+5K-d/2$.
    Thus for any affine function $\ell$,
    \begin{equation}\label{eq:ode}
        T(\widehat p-\ell)=A+h\ell'-2(1+hu)\ell+\frac{(5-t\ell)K-d/2-\ell}E .
    \end{equation}
    We have $10-5h/2\le A\le10-7h/3$ by the bounds on $(u-u(0))/t$ and \eqref{eq:zeros}.
    For $\ell=t$ the numerator of the fraction is negative.
    Using $1/E<3Q/17$, $3QK>7+2h$ and $2u\le1$, we get
    \begin{align*}
        17T(\widehat p-t)&>17\{10-3h/2-(2+h)t\}+5(7+2h)-9t^2-3Q(d/2+t)\\
        &=1/2-10t+23t^2+3(9-d)Q/2>2-11t+23t^2>7t^2 .
    \end{align*}
    Indeed $3(9-d)Q/2>Q/8>3/2-t$ and $2+16t^2\ge8\sqrt2\,t$.

    For the upper bound use $B\ge4+h$ in $TU$ and $1/E>Q/6$ in
    $T\widehat p=A-(d/2-5K)/E$. Since $d/2=7/2+3\kappa$,
    \begin{align*}
        6T(U-\widehat p)&\ge6\{(4+h)U-10+17h/15\}+Q(7/2+3\kappa-5K_+)\\
        &=(42\kappa-391/30)h^2+(63/10-18\kappa)t+17\kappa th>5th
    \end{align*}
    by $5/16<\kappa<13/40$. Both gaps dominate $|T(m-\widehat p)|$,
    so $T(m-t),T(U-m)>0$. Integrate $(W/h)Tw=-(Ww)'$ up to one.
\end{proof}

\subsection{Verification of the pointwise sign condition}\label{subsec:planar-sign}
Fix $0<t<1$ and write $m=m_i/\beta$, $s=s_i$.
By \eqref{eq:radial-bounds} and the definition of $D$,
\begin{equation}\label{eq:D-m-bounds}
    t<m<\frac14+\frac65t,\qquad
    \frac{D}{\beta^2}=\frac85t^3\{5-(6+B)t\}\leq8t^3(1-2t).
\end{equation}
Put $\rho=1/t$. By concavity the minimum of $m(1-m)/t^2$ on the closed
interval in \eqref{eq:D-m-bounds} is the smaller of
\begin{equation*}
    H_-=\rho-1,\qquad H_+=\left(\frac{\rho}4+\frac65\right)
    \left(\frac{3\rho}4-\frac65\right)\ge\frac65\rho-\frac{48}{25}.
\end{equation*}
Here we used the tangent at $\rho=8/5$. By \eqref{eq:change},
$|s-1|<\tfrac{29}{192}(5+t)$.
If $t\le1/2$, then $s<11/6$. Using $B\ge4+h\ge9/2$ when $D>0$ gives
\begin{equation*}
    \frac{sD}{\beta^2t^2}+\frac{15t}2
    \le\max\left\{\frac{15t}2,\frac{133}{6}t-\frac{154}5t^2\right\}<4 .
\end{equation*}
On the other hand, AM--GM gives
$H_-+15t/2\ge\sqrt{30}-1>4$ and $H_++15t/2\ge6-48/25>4$.

If $t>1/2$, then $D<0$ and only $H_+<0$ needs attention.
In that case $t>5/8$, so $s>3/32+3h/20$ gives $ts>3/32$.
Using the same tangent and $6\rho/5+3t/2\ge6/\sqrt5>48/25+3/4$, we get
\begin{equation*}
    \frac{sD}{\beta^2t^2}<\tfrac34(1-2t)<\tfrac65\rho-\tfrac{48}{25}\le H_+ .
\end{equation*}
This proves \eqref{eq:goal-sign}, hence \eqref{eq:form} by \eqref{eq:main-decomp}.
Returning to $v$ in \eqref{eq:form}, equality forces $v=0$ a.e.\ on $\{t>1\}$ and $qv=0$ a.e.\ on $\{t<1\}$
since $\xi$ is bi-Lipschitz. Thus for $v\ne0$ we have $q=0$ and $\xi=\eta$,
completing the proofs of \cref{lem:comp,thm:planar}.

\raggedbottom
\section*{Acknowledgments}
The authors thank Hao Liu (Tsinghua University) and Guotao Huang (Tsinghua University) for their help with the proofs in this paper.

The authors acknowledge the use of AI tools for English-language editing, manuscript polishing, and assistance with mathematical proofs. They take full responsibility for the mathematical content, arguments, and final version of the manuscript.

\bibliographystyle{CY-PPW-261213}
\bibliography{CY-PPW-261213}

\vspace{1cm}

\end{document}